\documentclass[11pt]{article}
\usepackage[margin=1in]{geometry}
\usepackage{amsmath,amssymb,amsthm,graphicx,float}
\usepackage[numbers]{natbib}
\usepackage{hyperref}
\hypersetup{colorlinks=true,linkcolor=blue,citecolor=blue,urlcolor=blue}
\newcommand{\doi}[1]{\href{https://doi.org/#1}{doi:\nolinkurl{#1}}}
\newcommand{\ip}[2]{\langle #1,#2\rangle}
\newcommand{\norm}[1]{\lVert #1\rVert}
\newcommand{\qc}{q_{\mathrm c}}
\newcommand{\RR}{\mathbb R}
\newtheorem{theorem}{Theorem}
\newtheorem{lemma}{Lemma}
\newtheorem{proposition}{Proposition}
\newtheorem{corollary}{Corollary}
\theoremstyle{remark}
\newtheorem{remark}{Remark}
\title{On the Global Convergence of Anderson Acceleration}
\author{Thanin Quartz \quad Jun Liu \quad Hans De Sterck\\[0.5em]
{\normalsize University of Waterloo, Department of Applied Mathematics}\\[0.25em]
{\small Emails: \href{mailto:tquartz@uwaterloo.ca}{tquartz@uwaterloo.ca}, \href{mailto:j.liu@uwaterloo.ca}{j.liu@uwaterloo.ca}, \href{mailto:hans.desterck@uwaterloo.ca}{hans.desterck@uwaterloo.ca}}}
\date{}
\begin{document}
\maketitle
\begin{abstract}
    Across fields like scientific computing and optimization, Anderson acceleration (AA) is regularly used to accelerate fixed-point iterations $x_{n+1} = g(x_n)$; however, it can fail to converge globally even when the underlying iteration is guaranteed to. In this paper, we investigate which global Lipschitz constants $q < 1$ guarantee convergence of ordinary, undamped AA($m$), with memory $m$, from every starting point on a real Hilbert space. We prove that AA(1) converges R-linearly to the unique fixed point $x_*$ from every starting point whenever $g$ is globally $q$-Lipschitz with $q < \qc = (3 + 2\sqrt{5})/11$, and extend this convergence to the endpoint $q = \qc$ in the finite-dimensional setting provided that $g$ is differentiable everywhere. The threshold is sharp even in one dimension, where a $\qc$-Lipschitz map with a corner produces an AA(1) four-cycle that can also occur for a smooth $q$-Lipschitz map whenever $\qc < q < 1$. For every $m \ge 2$ and $q \in (0, 1)$, we construct smooth, separable $q$-Lipschitz maps on $\mathbb{R}^m$ for which AA($m$) diverges at an arbitrarily fast exponential rate. Each map is a unit gradient step for a smooth strongly convex objective with condition number at most $(1 - q)^{-1}$, so AA($m$) can escape to infinity even on arbitrarily well-conditioned problems. We also prove a two-step local estimate for AA(1) that gives a root-linear convergence factor strictly below $\Vert Dg(x_*) \Vert$ under a degree-one polynomial condition on $Dg(x_*)$. Combined with our global theory, this accelerated rate holds from every starting point whenever $q < \qc$, and at $q = \qc$ for differentiable maps in finite dimension.
\end{abstract}
\section{Introduction}\label{sec:introduction}

When $g$ is a contraction with Lipschitz constant $q < 1$ on a Hilbert space,
the iteration $x_{n+1} = g(x_n)$ converges to its unique fixed point $x_*$ from
every starting point. Anderson's method (now commonly called Anderson
acceleration), introduced for nonlinear integral equations~\cite{Anderson1965}, instead sets the
next iterate to an affine combination of recent values of $g$ within a fixed
memory length $m$, denoted AA($m$). In the formulation of Walker and Ni~\cite{WalkerNi2011} on a real Hilbert space,
the weights solve a least-squares problem minimizing the norm of the
corresponding combination of residuals $g(x_i) - x_i$. Putting all the weight
on the current residual recovers the ordinary update, so this minimum is at
most $\Vert g(x_n) - x_n \Vert$. When $g$ is nonlinear, however, the minimized
combination is not the residual of the next iterate, and the stored residuals can
cancel to make the minimum zero even as the true residual grows, breaking the
global convergence guarantee that contractions enjoy~\cite[Proposition~1]{MaiJohansson2020}. This breakdown
raises a natural question. Which global Lipschitz constants $q < 1$ restore
convergence of Anderson acceleration from every starting point in a real
Hilbert space, and how does this condition depend on the memory length $m$?

This global question matters in practice because Anderson acceleration is
widely used in scientific computing to reduce the number of costly fixed-point
evaluations, including in applications where the governing equations give
a global Lipschitz bound on the update map. For example, in electronic
structure calculations, the initial electron density is often assembled from
the densities of isolated atoms~\cite{FHIaimsManual}. Each iteration solves a Kohn--Sham eigenvalue problem to
obtain an updated density, and Anderson mixing uses previous
updates to seek a self-consistent density~\cite{HerbstLevitt2021}. Anderson acceleration is also used
in steady incompressible flow, where each Picard step holds the advecting
velocity fixed and solves a linear system for the next velocity field. For the
discretization studied by Pollock, Rebholz, and Xiao~\cite{PollockRebholzXiao2019},
the viscosity and forcing give a global Lipschitz bound on this Picard map in
the energy norm. In both settings, a global convergence guarantee would justify
using Anderson acceleration from the available initial field, even when its
distance to a solution is unknown.

Existing convergence theory for ordinary AA($m$) leaves this global question
largely open. For affine contractions, Toth and
Kelley~\cite{TothKelley2015} proved global convergence, while their local
theory for smooth nonlinear contractions covers AA(1) and extends to larger
memories if the weights remain bounded. To analyze nonlinear steps more directly,
Evans, Pollock, Rebholz, and Xiao~\cite{EvansEtAl2020}
derived one-step estimates whose leading term is proportional to the mixed
residual norm. Pollock and Rebholz~\cite{PollockRebholz2021}
sharpened these one-step estimates at arbitrary memory depth under a
quantitative independence condition on the differences between successive
residuals. Their analysis also covers a class of noncontractive maps. For AA(1),
Bian, Chen, and Kelley~\cite{BianChenKelley2021} proved that each step contracts the residual norm when $g$
has Lipschitz constant $q < 2 - \sqrt{3}$ near $x_*$ and the iteration starts
sufficiently close. If this bound holds globally, their proof applies on
arbitrarily large balls and hence from every starting point.

For larger Lipschitz constants, however, global convergence can fail.
Addressing the question raised by Fu, Zhang, and Boyd~\cite{FuZhangBoyd2020},
Mai and Johansson~\cite{MaiJohansson2020} showed
that AA(1) applied to a contractive gradient step for a strongly convex scalar
objective can approach a four-cycle. Here AA(1) coincides with the scalar
secant method, for which Burdakov, Dai, and Huang~\cite{BurdakovDaiHuang2019} had
exhibited an exact four-cycle from a prescribed initial pair. For $m \ge 2$,
Lerman and Zhang~\cite{LermanZhang2026}
constructed a locally contractive scalar map for which some choices of
minimizing weights lead to divergence from starting points arbitrarily close to
its fixed point. To restore global convergence, Chen and
Kelley~\cite{ChenKelley2019} required nonnegative weights and obtained
convergence for contractions on convex invariant sets.
Zhang, O'Donoghue, and Boyd~\cite{ZhangODonoghueBoyd2020}
proved global convergence of a safeguarded type-I Anderson method for
nonexpansive maps on $\RR^d$ with a fixed point.
Ouyang et al.~\cite{OuyangEtAl2023}
regularize the least-squares problem adaptively, and
Bian and Li~\cite{BianLi2026}
test the actual residual at the proposed Anderson iterate, taking a relaxed
fixed-point step if the test fails.

We resolve this question for ordinary, undamped AA($m$) on a real Hilbert
space (Section~\ref{subsec:main-theorems}). For AA(1), global R-linear
convergence holds for $q<\qc=(3+2\sqrt{5})/11$, extends to $q=\qc$ for
differentiable maps in finite dimension, and fails for smooth scalar maps
whenever $\qc<q<1$. For every $m\ge2$ and $q\in(0,1)$, smooth $q$-Lipschitz
maps with unique minimizing weights at every step can diverge
exponentially. Our global theory also extends a two-step local rate below
$\norm{Dg(x_*)}$ for AA(1) to every starting point
(Section~\ref{subsec:sharper-rate}).

\section{Preliminaries and main results}\label{sec:main-results}
If $g$ has Lipschitz constant $q < 1$, each step of the fixed-point iteration $x_{n+1} = g(x_n)$ reduces the distance to the fixed point by a factor of at most $q$. Anderson acceleration combines recent values of $g$ with weights that can be negative, so an accelerated step can move farther from the fixed point. For each memory length, we study which values of $q$ guarantee convergence from every starting point.

\subsection{Fixed-point residuals and convergence}\label{subsec:fixed-point-residuals}
Let $\mathcal H$ be a real Hilbert space with inner product $\langle\cdot,\cdot\rangle$ and norm $\norm{\cdot}$. Assume $g\colon\mathcal H\to\mathcal H$ satisfies $\norm{g(x)-g(z)}\le q\norm{x-z}$ for all $x,z\in\mathcal H$, with $0\le q<1$. Then $g$ has a unique fixed point $x_*$. For the residual $r(x)=g(x)-x$, the triangle inequality and $g(x_*)=x_*$ give
\begin{equation}\label{eq:residual-error}
 (1-q)\norm{x-x_*}\le\norm{r(x)}\le(1+q)\norm{x-x_*}.
\end{equation}

Let $(x_n)_{n\ge0}$ be the sequence generated by Anderson acceleration from $x_0\in\mathcal H$, and set $r_n=g(x_n)-x_n$.
We can quantify the rate that the iterates approach $x_*$ using only these residuals. Taking $n$th roots in the preceding bounds and using $(1\pm q)^{1/n} \to 1$ give
\[
 \limsup_{n\to\infty}\norm{r_n}^{1/n}
 =\limsup_{n\to\infty}\norm{x_n-x_*}^{1/n}.
\]

We call this common value the \emph{residual root-linear factor} (see De~Sterck and He~\cite[Definition~1.1]{DeSterckHe2022} for the error factor of a convergent sequence). When the factor is less than one, the iterates converge R-linearly to $x_*$, meaning that $\norm{x_n-x_*}\le C\theta^n$ for some $C>0$ and $0<\theta<1$. For the divergent iterate sequences constructed in Section~\ref{sec:divergence}, the factor exceeds one and measures how fast the residuals grow.

\subsection{Windowed Anderson acceleration}\label{subsec:windowed-aa}
Throughout this work, we denote Anderson acceleration with fixed integer memory $m \ge 1$ as AA($m$). Given $x_0 \in \mathcal H$, set $x_1 = g(x_0)$. At step $n \ge 1$, AA($m$) uses the current residual and up to $m$ preceding residuals, indexed by $I_n = \{\max(0,n-m),\ldots,n\}$. Following the affine-weight formulation of Walker and Ni~\cite[Algorithm~AA]{WalkerNi2011}, choose the weights $a_{n,i}$ and compute $x_{n+1}$ as follows:
\begin{alignat}{2}
 &\text{\itshape Choose weights} &\quad&
 \min_{\sum_{i\in I_n}a_i=1}\norm{\sum_{i\in I_n}a_i r_i},\notag\\
 &\text{\itshape Update the iterate} &\quad&
 x_{n+1}=\sum_{i\in I_n}a_{n,i}g(x_i).\label{eq:window-update}
\end{alignat}
The \emph{mixed residual} is defined as $y_n=\sum_{i\in I_n}a_{n,i}r_i$. Its norm
is the minimum value of the least-squares problem in \eqref{eq:window-update}.
Eliminating the current weight $a_{n,n}$ using the sum constraint gives
\[
 y_n=r_n+\sum_{\substack{i\in I_n\\ i<n}}a_{n,i}(r_i-r_n).
\]
If several weight vectors attain the minimum, we choose the one for
which the coefficients of the residual differences $r_i-r_n$, $i<n$,
have the smallest Euclidean norm. For AA(1), the only residual difference
in the sum for $y_n$ is $d_n=r_{n-1}-r_n$. If we write its coefficient as
$a_{n,n-1}=-\beta_n$, then the sum constraint gives $a_{n,n}=1+\beta_n$
and the mixed residual takes the form $y_n=r_n-\beta_n d_n$. Thus $\beta_n$
minimizes $\norm{r_n-\beta d_n}^2$ over $\beta\in\RR$. Setting the
derivative to zero at $\beta=\beta_n$ gives $\ip{r_n-\beta_n d_n}{d_n}=0$,
so $y_n$ is perpendicular to $d_n$. When $d_n\ne0$, this condition gives
\begin{equation}\label{eq:coefficient}
 \beta_n=\frac{\ip{r_n}{d_n}}{\norm{d_n}^2}.
\end{equation}
To see how the coefficient chosen from the residuals modifies the fixed-point
step, we substitute the weights $-\beta_n$ and $1+\beta_n$ into
\eqref{eq:window-update} to obtain
\begin{equation}\label{eq:update}
 x_{n+1}=g(x_n)+\beta_n\bigl(g(x_n)-g(x_{n-1})\bigr).
\end{equation}
If $d_n=0$, the least-squares objective equals $\norm{r_n}$ for every
$\beta$, so the minimum-norm rule selects $\beta_n=0$ and \eqref{eq:update}
reduces to the ordinary fixed-point step $x_{n+1}=g(x_n)$.

For any memory $m$, putting all the weight on $r_n$ is feasible, so the
mixed residual satisfies $\norm{y_n}\le\norm{r_n}$. To establish
convergence, we must also control the actual residual
$r_{n+1}=g(x_{n+1})-x_{n+1}$ at the new iterate. For nonlinear $g$, the
residuals in the window can cancel, giving $y_n=0$, even when $r_{n+1}\ne0$.
We therefore stop at the first $n$ for which $r_n=0$ and set $x_k=x_n=x_*$
for all $k>n$. With this convention, finite termination gives a residual
root-linear factor of zero.

\subsection{Main results}\label{subsec:main-theorems}
Our main results characterize when a Lipschitz bound guarantees global convergence of Anderson acceleration. We show that AA(1) converges from every starting point in $\mathcal{H}$ when the Lipschitz constant is sufficiently small, and we identify the sharp cutoff. Surprisingly, for each fixed $m \ge 2$ and each $q \in (0,1)$, there are smooth $q$-Lipschitz maps for which AA($m$) diverges from some starting point. Therefore, no positive Lipschitz bound guarantees global convergence of AA($m$) for $m \ge 2$.

\begin{theorem}[Global convergence of AA(1)]\label{thm:main}
Let $g\colon\mathcal H\to\mathcal H$ be a globally $q$-Lipschitz map on a real Hilbert space, with $0\le q<\qc$, where $\qc=(3+2\sqrt5)/11\approx0.679285$. For every $x_0\in\mathcal H$, the AA(1) iterates initialized by $x_1=g(x_0)$ converge R-linearly to the unique fixed point $x_*$ of $g$.
\end{theorem}

The key to proving this result is to study how the actual residual norms change over two consecutive AA(1) updates. Since $\norm{r_n}$ can exceed $\norm{r_{n-1}}$, we measure progress by tracking the smaller of the two squared residual norms in the current window,
\begin{equation}\label{eq:energy}
 E_n = \min\{\norm{r_{n-1}}^2, \; \norm{r_n}^2\},\quad n \ge 1.
\end{equation}
We will refer to $E_n$ as the \emph{window minima}. In Proposition~\ref{prop:energy}, we prove that $E_n$ is nonincreasing for $0\le q\le\qc$ and that, for $q < \qc$, the decrease from $E_n$ to $E_{n+2}$ is at least $\delta(q)E_n$, where

\begin{equation}\label{eq:delta}
 \delta(q) = \min \left\{\frac1{1000}, \; \qc^2 - \left(\frac{(1-\qc)q}{1-q}\right)^2\right\}.
\end{equation}

\begin{proposition}\label{prop:energy}
Suppose $g$ is globally $q$-Lipschitz with $0\le q\le\qc$, and consider AA(1) initialized by $x_1=g(x_0)$. Whenever $r_n\ne0$, we have $d_n\ne0$, so \eqref{eq:coefficient} determines $\beta_n$ at every such step. For every $n\ge1$ the window minima satisfy $E_{n+1}\le E_n$. If $q<\qc$, then $E_{n+2}\le(1-\delta(q))E_n$ for every $n\ge1$, and

\begin{equation}\label{eq:root-linear-bound}
 \limsup_{n\to\infty}\norm{r_n}^{1/n}
 =\limsup_{n\to\infty}\norm{x_n-x_*}^{1/n}
 \le (1-\delta(q))^{1/4}.
\end{equation}

\end{proposition}
For $q<\qc$, two AA(1) updates suffice to reduce the window minimum $E_n$ by at least a fixed fraction of its value. In Section~\ref{subsec:two-updates}, we iterate this estimate and relate $E_n$ to the individual residual norms to obtain \eqref{eq:root-linear-bound} and hence R-linear convergence. With larger memory, however, the mixed residual can vanish in every full window while the actual residual norms grow. For each fixed $m\ge2$ and $0<q<1$, Theorem~\ref{thm:larger-memory} shows that the residual root-linear factor of AA($m$) can be made arbitrarily large by choosing a smooth $q$-Lipschitz map $g\colon\RR^m\to\RR^m$ and a starting point $x_0\in\RR^m$.
\begin{theorem}[Divergence of AA($m$) for $m\ge2$]\label{thm:larger-memory}
Fix an integer $m\ge2$ and $q\in(0,1)$. For every $G>1$, there exist a smooth
$q$-Lipschitz map $g\colon\RR^m\to\RR^m$ fixing the origin and a starting point
$x_0\in\RR^m$ for which AA($m$), initialized by $x_1=g(x_0)$, has residual
root-linear factor greater than $G$. Along this orbit, $\norm{x_n}\to\infty$
and the least-squares problem in \eqref{eq:window-update} has a unique minimizer
at every step. The map $g$ can be chosen in the separable form
$g(z)=(g_1(z_1),\ldots,g_m(z_m))$ with $0<g_j'(t)<q$ for every $1\le j\le m$
and $t\in\RR$.
\end{theorem}

The dimension $m$ is the smallest in which the minimizing weights can
be unique in a full window. In $\RR^d$, eliminating $a_{n,n}$ leaves
a $d\times m$ least-squares matrix with columns
$r_{n-m}-r_n,\ldots,r_{n-1}-r_n$. If $d<m$, adding any multiple of a
nonzero null vector to a minimizer gives the same mixed residual.

\begin{remark}[Anderson-accelerated gradient descent]\label{rem:gradient-descent}
Mai and Johansson~\cite[Proposition~1]{MaiJohansson2020} showed that AA(1)
applied to gradient descent on a strongly convex scalar objective can
approach a four-cycle. For $m\ge2$, Theorem~\ref{thm:larger-memory} gives
iterates that escape to infinity even on smooth objectives with condition
number arbitrarily close to one. To see this, set
$F(z)=\sum_{j=1}^m\int_0^{z_j}(t-g_j(t))\,dt$. Then $g(z)=z-\nabla F(z)$
is a gradient step of size one. The Hessian of $F$ is diagonal with entries
$1-g_j'(z_j)\in(1-q,1)$, so $F$ is strongly convex with condition number
at most $(1-q)^{-1}$. Since $r_n=-\nabla F(x_n)$, the theorem also gives
$\limsup_{n\to\infty}\norm{\nabla F(x_n)}^{1/n}>G$ for any prescribed $G>1$.
\end{remark}

In Section~\ref{subsec:four-cycle}, we adapt the scalar construction of
Mai and Johansson cited in Remark~\ref{rem:gradient-descent} to obtain,
for each $\qc<q<1$, a smooth $q$-Lipschitz map whose AA(1) iterates
enter a four-cycle. At $q=\qc$, a map with a corner realizes the same
cycle. Section~\ref{subsec:smooth} shows that in finite dimension any
failure of convergence at this endpoint would force such a corner at an
accumulation point of the iterates. The following theorem gives the
resulting convergence guarantee for differentiable maps and bounds the
asymptotic ratio of consecutive residual norms.
\begin{theorem}[AA(1) for differentiable maps]\label{thm:smooth}
Let $g\colon\RR^d\to\RR^d$ be differentiable everywhere and globally
$q$-Lipschitz, with $0\le q\le\qc$. For every $x_0\in\RR^d$, the AA(1)
iterates initialized by $x_1=g(x_0)$ converge to the fixed point $x_*$.
Unless the iteration terminates, the residuals satisfy
\[
 \limsup_{n\to\infty}\frac{\norm{r_{n+1}}}{\norm{r_n}}
 \le\norm{Dg(x_*)}_2\le q.
\]
\end{theorem}

In Section~\ref{subsec:sharper-rate}, we use the two-update analysis developed
for global convergence to obtain a sharper local rate for AA(1).
\begin{theorem}[A two-step local rate for AA(1)]\label{thm:local-two-step-rate}
Let $U$ be a neighborhood of $x_*$ in a real Hilbert space $\mathcal H$,
and let $g\colon U\to\mathcal H$ fix $x_*$. Assume $g$ is Fr\'echet
differentiable at $x_*$ with $M=Dg(x_*)$ and $0<Q=\norm M<1$. Suppose a real
polynomial $p(z)=a+bz$ satisfies $p(1)=1$ and $\eta=\norm{p(M)}/Q<1$,
and set $\gamma=(\eta+b)/(1+b)$. For every $x_0$ sufficiently close to $x_*$,
AA(1) initialized by $x_1=g(x_0)$ either reaches $x_*$ or converges to it with
\[
 \limsup_{n\to\infty}\frac{\norm{r_{n+2}}}{\norm{r_n}}\le Q^2\gamma
 \quad\text{and}\quad
 \limsup_{n\to\infty}\norm{r_n}^{1/n}\le Q\sqrt{\gamma}<Q.
\]
The errors $\norm{x_n-x_*}$ have the same root-linear factor as the residuals.
\end{theorem}

\begin{corollary}[Rate from every starting point]\label{cor:two-step-rate}
Suppose $g\colon\mathcal H\to\mathcal H$ satisfies the local hypotheses of
Theorem~\ref{thm:local-two-step-rate} at $x_*$ and is globally $q$-Lipschitz.
If $q<\qc$, the conclusions of the theorem hold for every $x_0\in\mathcal H$
with the same $Q$ and $\gamma$. They also hold at $q=\qc$ if $\mathcal H$
is finite dimensional and $g$ is differentiable everywhere.
\end{corollary}

\section{Global convergence of AA(1)}\label{sec:aa1-convergence}
For $q\le\qc$, we begin the proof of Proposition~\ref{prop:energy} by showing that the window minima defined in \eqref{eq:energy} are nonincreasing. Since $r_n$ belongs to both windows, $E_{n+1}\le\norm{r_n}^2=E_n$ whenever $\norm{r_n}\le\norm{r_{n-1}}$. For $d_n\ne0$, writing $r_{n-1}=r_n+d_n$ and using the coefficient formula \eqref{eq:coefficient} gives
\begin{equation}\label{eq:order}
 \norm{r_{n-1}}^2-\norm{r_n}^2
 =2\ip{r_n}{d_n}+\norm{d_n}^2
 =(1+2\beta_n)\norm{d_n}^2.
\end{equation}
By \eqref{eq:order}, the remaining case $\norm{r_n}>\norm{r_{n-1}}$ is equivalent to
$\beta_n<-1/2$. Then $E_n=\norm{r_{n-1}}^2$, so the next window
$\{r_n,r_{n+1}\}$ gives $E_{n+1}\le E_n$ exactly when
$\norm{r_{n+1}}\le\norm{r_{n-1}}$. To prove this bound, we use the update for
$x_n$ to relate $x_n-x_{n-1}$ to $r_{n-1}$ and $r_n$, then apply the
Lipschitz condition to $(x_{n+1},x_n)$ and $(x_{n+1},x_{n-1})$.

\subsection{Comparing the AA(1) and ordinary fixed-point steps}\label{subsec:consecutive}
For every $q<1$, Lemma~\ref{lem:step-comparison} bounds the distance between
the AA(1) step $s_n=x_n-x_{n-1}$ and the ordinary fixed-point step
$r_{n-1}=g(x_{n-1})-x_{n-1}$. When $q\le\qc$, Lemma~\ref{lem:history}
uses these estimates to bound $\norm{s_n}$ above and below by fixed multiples
of $\norm{r_{n-1}}$. In this range, the angle between the steps is at most
$\arccos(1/\sqrt3)$ whenever $r_{n-1}\ne0$.

\begin{lemma}\label{lem:step-comparison}
Let $g$ be globally $q$-Lipschitz with $0\le q<1$ and initialize AA(1) by $x_1=g(x_0)$. For each $n\ge1$, the step $s_n=x_n-x_{n-1}$ satisfies
\begin{align}
 \norm{s_n-r_{n-1}}&\le q\left(\norm{s_n-\tfrac12 r_{n-1}}+\tfrac12\norm{r_{n-1}}\right),\label{eq:midpoint}\\
 \norm{s_n-r_{n-1}}&\le\frac{q}{1-q}\norm{r_{n-1}}.\label{eq:step-bound}
\end{align}
\end{lemma}
\begin{proof}
Initialization gives $s_1=x_1-x_0=r_0$, and if $r_{n-1}=0$, the stopping rule gives $s_n=0$. In either case the left-hand side of \eqref{eq:midpoint} and \eqref{eq:step-bound} vanishes. For $n\ge2$ with $r_{n-1}\ne0$, the preceding update \eqref{eq:update} and the identity $r_{n-1}-y_{n-1}=\beta_{n-1}d_{n-1}$ give
\[
\begin{aligned}
 s_n-r_{n-1}&=\beta_{n-1}\bigl(g(x_{n-1})-g(x_{n-2})\bigr),\\
 s_n-y_{n-1}&=(s_n-r_{n-1})+\beta_{n-1}d_{n-1}=\beta_{n-1}s_{n-1}.
\end{aligned}
\]
Since $s_{n-1}=x_{n-1}-x_{n-2}$, applying the Lipschitz condition to the first identity and using the second gives $\norm{s_n-r_{n-1}}\le q|\beta_{n-1}|\norm{s_{n-1}} =q\norm{s_n-y_{n-1}}$. To bound the last norm in terms of $s_n$ and $r_{n-1}$, we split the difference at the midpoint $\tfrac12 r_{n-1}$, writing $s_n-y_{n-1}=(s_n-\tfrac12 r_{n-1})+(\tfrac12 r_{n-1}-y_{n-1})$. By least-squares orthogonality, $y_{n-1}\perp(r_{n-1}-y_{n-1})$, so the second term has norm $\tfrac12\norm{r_{n-1}}$ and the triangle inequality gives
\[
\begin{aligned}
 \norm{s_n-r_{n-1}}&\le q\norm{s_n-y_{n-1}}\\
 &\le q\bigl(\norm{s_n-\tfrac12 r_{n-1}}+\norm{y_{n-1}-\tfrac12 r_{n-1}}\bigr)\\
 &=q\bigl(\norm{s_n-\tfrac12 r_{n-1}}+\tfrac12\norm{r_{n-1}}\bigr).
\end{aligned}
\] 
This proves \eqref{eq:midpoint}. Since $\norm{s_n-\tfrac12 r_{n-1}}\le\norm{s_n-r_{n-1}}+\tfrac12\norm{r_{n-1}}$, rearranging \eqref{eq:midpoint} gives $(1-q)\norm{s_n-r_{n-1}}\le q\norm{r_{n-1}}$, which is \eqref{eq:step-bound}.
\end{proof}

For $q\le\qc$, the next lemma uses \eqref{eq:midpoint} to bound the angle between the AA(1) step $s_n$ and the ordinary fixed-point step $r_{n-1}$. In Case~2 of Section~\ref{subsec:new-residual}, we combine the lemma with the two Lipschitz comparisons at $x_{n+1}$ to show that $\norm{r_{n+1}}\le\norm{r_{n-1}}$.

\begin{lemma}\label{lem:history}
Under the assumptions of Lemma~\ref{lem:step-comparison}, suppose further that $q\le\qc$ and set $\alpha=1-\qc$. For every $n\ge1$, the scaled step $p_n=\alpha s_n$ satisfies
\begin{align}
 B_n&:=\qc^2\norm{r_{n-1}}^2-\norm{p_n-\alpha r_{n-1}}^2
     \ge\left[\qc^2-\left(\frac{\alpha q}{1-q}\right)^2\right]\norm{r_{n-1}}^2,\label{eq:B}\\
 F_n&:=\ip{p_n}{r_{n-1}-p_n}\ge0.\label{eq:F}
\end{align}
Moreover, $\ip{p_n}{r_{n-1}}\ge\norm{p_n}\,\norm{r_{n-1}}/\sqrt3$, $\norm{r_{n-1}}/10\le\norm{p_n}\le\norm{r_{n-1}}$, and $\norm{d_n}\ge\norm{p_n}$.
\end{lemma}
\begin{proof}
Since $p_n=\alpha s_n$, we have $\norm{p_n-\alpha r_{n-1}}^2=\alpha^2\norm{s_n-r_{n-1}}^2$. Squaring the step bound \eqref{eq:step-bound} gives an upper bound on the term subtracted in the definition of $B_n$, so
\[
\begin{aligned}
 B_n
 &=\qc^2\norm{r_{n-1}}^2-\alpha^2\norm{s_n-r_{n-1}}^2\\
 &\geq \left[\qc^2-\left(\frac{\alpha q}{1-q}\right)^2\right]\norm{r_{n-1}}^2.
\end{aligned}
\]
This proves \eqref{eq:B}. Since $\alpha=1-\qc\le 1-q$, we have $\alpha q/(1-q)\le q\le\qc$. Thus the coefficient in brackets is nonnegative, and it is strictly positive when $q<\qc$. To bound $\ip{p_n}{r_{n-1}}$ from below, set $u=\norm{s_n-\tfrac12 r_{n-1}}$ and $v=\tfrac12\norm{r_{n-1}}$. Squaring \eqref{eq:midpoint} gives $\norm{s_n-r_{n-1}}^2\le q^2(u^2+2uv+v^2)$. For $\lambda>0$, $(\lambda u-v)^2\ge0$ implies $2uv\le\lambda u^2+\lambda^{-1}v^2$, so using $q\le\qc$ yields
\begin{equation}\label{eq:weighted-midpoint}
 \norm{s_n-r_{n-1}}^2\le\qc^2(1+\lambda)\norm{s_n-\tfrac12 r_{n-1}}^2
       +\tfrac{\qc^2}{4}(1+\lambda^{-1})\norm{r_{n-1}}^2.
\end{equation}
To prove \eqref{eq:F}, we factor $\qc^2$ out of the right-hand side of \eqref{eq:weighted-midpoint} and expand the first norm. The coefficient of $\norm{r_{n-1}}^2$ is $\tfrac14(2+\lambda+\lambda^{-1}) =(1+\lambda)^2/(4\lambda)$, so
\[
 \begin{aligned}
 (1+\lambda)\norm{s_n-\tfrac12 r_{n-1}}^2
   +\tfrac14(1+\lambda^{-1})\norm{r_{n-1}}^2
 &= (1+\lambda)\bigl(\norm{s_n}^2-\ip{s_n}{r_{n-1}}\bigr)
    +\frac{(1+\lambda)^2}{4\lambda}\norm{r_{n-1}}^2\\
 &= \norm{s_n}^2+
    \lambda\left\|s_n-\frac{1+\lambda}{2\lambda}r_{n-1}\right\|^2.
 \end{aligned}
\]
We keep $\norm{s_n}^2$ separate and write the remaining terms as $\lambda\norm{s_n-c\,r_{n-1}}^2$. Expanding this square gives the cross term $-2\lambda c\ip{s_n}{r_{n-1}}$, so matching its coefficient with $-(1+\lambda)$ gives $c=(1+\lambda)/(2\lambda)$. Since $p_n=\alpha s_n$, we choose $(1+\lambda)/(2\lambda)=1/\alpha$ so that the vector in the last norm is $(p_n-r_{n-1})/\alpha$. This gives $\lambda=\alpha/(2-\alpha)=\alpha/(1+\qc)$, and
\eqref{eq:weighted-midpoint} becomes
\begin{equation}\label{eq:scaled-midpoint-bound}
 \norm{s_n-r_{n-1}}^2 \le \qc^2\norm{s_n}^2+ \frac{\qc^2}{\alpha(1+\qc)}\norm{r_{n-1}-p_n}^2.
\end{equation}
Since $s_n-r_{n-1}=\qc s_n-(r_{n-1}-p_n)$, we expand its norm squared to get  the identity in $F_n$,
\begin{equation}\label{eq:step-norm-expansion}
 \norm{s_n-r_{n-1}}^2
 =\qc^2\norm{s_n}^2-\frac{2\qc}{\alpha}F_n+\norm{r_{n-1}-p_n}^2.
\end{equation}
When we substitute \eqref{eq:step-norm-expansion} into \eqref{eq:scaled-midpoint-bound}, the terms $\qc^2\norm{s_n}^2$ on the two sides cancel. Rearranging and using $\alpha(1+\qc)=1-\qc^2$, we obtain
\[
 F_n\ge\frac{1-2\qc^2}{2\qc(1+\qc)}\norm{r_{n-1}-p_n}^2\ge0,
\]
where the last inequality follows from $\qc^2<1/2$. This proves \eqref{eq:F}. Consequently, as $F_n \geq 0$, $\norm{p_n}^2\le\ip{p_n}{r_{n-1}}\le\norm{p_n}\,\norm{r_{n-1}}$, so $\norm{p_n}\le\norm{r_{n-1}}$. To bound the angle between $p_n$ and $r_{n-1}$, take $\lambda=3/7$ in \eqref{eq:weighted-midpoint}. Since $\qc^2<7/15$, the right-hand side is at most $\tfrac23\norm{s_n-\tfrac12 r_{n-1}}^2+\tfrac7{18}\norm{r_{n-1}}^2$. Expanding and using the arithmetic--geometric mean inequality gives
\[
 \ip{s_n}{r_{n-1}}\ge\tfrac14\norm{s_n}^2+\tfrac13\norm{r_{n-1}}^2        \ge\frac{\norm{s_n}\,\norm{r_{n-1}}}{\sqrt3}.
\]
Multiplying by $\alpha$ gives $\ip{p_n}{r_{n-1}}\ge\norm{p_n}\,\norm{r_{n-1}}/\sqrt3$. Thus, whenever both vectors are nonzero, the cosine of the angle between them is at least $1/\sqrt3$. The first inequality in the preceding display also gives $\norm{s_n}\ge\norm{r_{n-1}}/3$ by Cauchy--Schwarz. Since $\alpha>3/10$, we obtain $\norm{p_n}=\alpha\norm{s_n}\ge\norm{r_{n-1}}/10$. Finally, $d_n=s_n-(g(x_n)-g(x_{n-1}))$ gives $\norm{d_n}\ge(1-q)\norm{s_n}\ge\norm{p_n}$.
\end{proof}

\subsection{A bound for the next residual}\label{subsec:new-residual}
By \eqref{eq:order}, $\norm{r_n}>\norm{r_{n-1}}$ exactly when $\beta_n<-1/2$.
In this case $E_n=\norm{r_{n-1}}^2$, so the next window satisfies
$E_{n+1}\le E_n$ if and only if $\norm{r_{n+1}}\le\norm{r_{n-1}}$.
Proposition~\ref{prop:residual} bounds $\norm{r_{n+1}}$ throughout the
larger range $\beta_n\le-9/20$. For $q<\qc$, this extension guarantees a
fixed fractional decrease from $\norm{r_{n-1}}^2$ to $\norm{r_{n+1}}^2$
even when the factor $1+2\beta_n$ in \eqref{eq:order} is close to zero.

\begin{proposition}\label{prop:residual}
Suppose $0\le q\le\qc$ and $\beta_n\le-9/20$ at step $n\ge1$ of AA(1)
initialized by $x_1=g(x_0)$. Then $\delta(q)$ from \eqref{eq:delta} is
positive for $q<\qc$, vanishes at $q=\qc$, and gives the bound
\[
 \norm{r_{n+1}}^2\le(1-\delta(q))\norm{r_{n-1}}^2.
\]
If $q=\qc$ and $\norm{r_{n+1}}=\norm{r_{n-1}}>0$, then
$\beta_n=1-\phi$, $(1-\qc)s_n=r_{n-1}$,
$r_n=-\phi r_{n-1}$, and $r_{n+1}=-r_{n-1}$, where $\phi=(1+\sqrt5)/2$ is the golden ratio.
\end{proposition}

\begin{proof}
Fix a step $n$ with $\beta_n\le-9/20$, and set $a=1+\beta_n$, $t=-\beta_n$, and
$v=g(x_n)-g(x_{n-1})$. By \eqref{eq:update} and the definition $r_i=g(x_i)-x_i$,
we have $x_{n+1}-x_n=r_n-tv$ and $x_{n+1}-x_{n-1}=r_{n-1}+av$.
Since $g(x_{n+1})=x_{n+1}+r_{n+1}$, the corresponding image differences
are $r_{n+1}-tv$ and $r_{n+1}+av$. Applying the Lipschitz condition
to each pair places $r_{n+1}$ in both balls
\begin{equation}\label{eq:balls}
 \begin{aligned}
 \norm{r_{n+1}-tv}&\le q\norm{r_n-tv},\\
 \norm{r_{n+1}+av}&\le q\norm{r_{n-1}+av}.
 \end{aligned}
\end{equation}

Write $d=d_n=r_{n-1}-r_n=s_n-v$.
The stopping rule and $\beta_n\le-9/20$ give $r_{n-1}\ne0$, so
Lemma~\ref{lem:history} gives $p_n,d\ne0$. For any two iterates, write
\[
 S_{ij}:=\qc^2\norm{x_i-x_j}^2-\norm{g(x_i)-g(x_j)}^2\ge0.
\]
With $\qc$ in place of $q$, the squared comparisons in \eqref{eq:balls}
are $S_{n+1,n}\ge0$ and $S_{n+1,n-1}\ge0$. For $\beta_n\le-9/10$,
the comparison with $x_{n-1}$ suffices, while on the remaining interval
we use both comparisons.

\smallskip
\noindent\emph{Case 1 ($\beta_n\le-9/10$).}
At $\beta_n=-1$ the correction $av$ vanishes and $x_{n+1}=g(x_{n-1})$.
With $\rho=\norm{p_n}/\norm{r_{n-1}}$, we seek the bound $|a|\rho\le1/12$, since
$\norm v\le\qc\norm{p_n}/\alpha$ will then give $\norm{av}\le\qc\norm{r_{n-1}}/(12\alpha)$.
The Lipschitz comparison for $x_n$ and $x_{n-1}$ controls $p_n$ and $d$.
Since $d=s_n-v$ and $p_n=(1-\qc)s_n$, it factors as
\begin{equation}\label{eq:sector}
\begin{aligned}
 S_{n,n-1}&=\ip{d-p_n}{(1+\qc)s_n-d}=\ip{\qc s_n-v}{\qc s_n+v}\\
           &=\qc^2\norm{s_n}^2-\norm v^2\\
           &\ge(\qc^2-q^2)\norm{s_n}^2\ge0.
\end{aligned}
\end{equation}
Expanding the first inner product gives
$\qc^2\norm d^2-\norm{d-(1+\qc)p_n}^2=(1-\qc^2)S_{n,n-1}\ge0$.
By \eqref{eq:coefficient} and $r_{n-1}=r_n+d$, we have $a=\ip{r_{n-1}}{d}/\norm d^2$.
To use this expression for $a$, we write the norm estimate as
\[
 \left\|p_n-(1+\qc)\frac{\norm{p_n}^2}{\norm d^2}d\right\|
 =\frac{\norm{p_n}}{\norm d}\norm{d-(1+\qc)p_n}\le\qc\norm{p_n}.
\]
The inner product of the vector on the left with $r_{n-1}$ is
$\ip{p_n}{r_{n-1}}-(1+\qc)a\norm{p_n}^2$. Applying Cauchy--Schwarz and dividing by
$\norm{p_n}\,\norm{r_{n-1}}$ gives $\ip{p_n}{r_{n-1}}/(\norm{p_n}\,\norm{r_{n-1}})\le\qc+(1+\qc)a\rho$.
The left-hand side is at least $1/\sqrt3>4/7$ by Lemma~\ref{lem:history}
and at least $\rho$ since $F_n\ge0$. Together with $10a\rho\le\rho$,
which follows from $a\le1/10$, these bounds give
\[
 -\frac1{12}<\frac{4/7-\qc}{1+\qc}\le a\rho
 \le\frac{\qc}{9-\qc}<\frac1{12},
\]
using $\qc<17/25$. This proves $|a|\rho\le1/12$ for either sign of $a$.
Substituting the resulting bound on $\norm{av}$ into the comparison with
$x_{n-1}$ in \eqref{eq:balls} gives
\begin{equation}\label{eq:older-image-bound}
 \norm{r_{n+1}}\le\qc\norm{r_{n-1}+av}+\norm{av}
 \le\left(\qc+\frac{\qc(1+\qc)}{12(1-\qc)}\right)\norm{r_{n-1}}
 \le\frac{391}{400}\norm{r_{n-1}}.
\end{equation}
The last inequality again uses $\qc<17/25$. Since
$(391/400)^2<1-1/1000$ and $\delta(q)\le1/1000$, this gives the required
decrease and excludes equality at $q=\qc$.

\smallskip
\noindent\emph{Case 2 ($-9/10\le\beta_n\le-9/20$).}
Here $a,t>0$ and $a+t=1$. To see why we combine both comparisons,
consider a scalar candidate for equality at $q=\qc$. Normalize $r_{n-1}=1$ and
take $p_n=r_{n-1}$, so $s_n=1/\alpha$ and $B_n=F_n=0$ in \eqref{eq:B} and
\eqref{eq:F}. The mixed residual $y=y_n=a\,r_n+t\,r_{n-1}$ is
orthogonal to $d$, and $|d|\ge|p_n|=1$, so $y=0$. From $y=1-ad$
we obtain $d=1/a$, $r_n=-t/a$, and
$v=1/\alpha-1/a$. The displacements in \eqref{eq:balls} reduce to
$-t/\alpha$ and $a/\alpha$, so the left endpoints of the two scalar
intervals are $-t^2/a$ and $1-(1+\qc)a/\alpha$, respectively.
For both to equal $r_{n+1}=-1$, as in Figure~\ref{fig:geometry}(a), we
need $t^2=a=1-t$ and $(1+\qc)a=2(1-\qc)$. The first condition gives
$\beta_n=-t=1-\phi$ and $a=\phi^{-2}$, and the second gives
$\qc=(2\phi^2-1)/(2\phi^2+1)=(3+2\sqrt5)/11$.
Both comparisons thus attain equality at the residual triple
$(1,-\phi,-1)$, where the two window minima agree.

\begin{figure}[H]
\centering
\begin{minipage}[t]{0.49\textwidth}
\centering
\includegraphics[width=\linewidth]{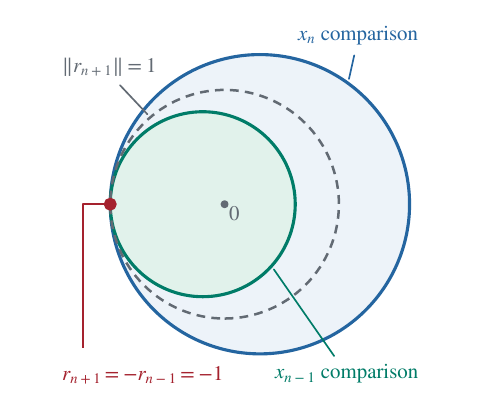}
\par\smallskip
{\small (a) The two constraints on $r_{n+1}$.}
\end{minipage}\hfill
\begin{minipage}[t]{0.49\textwidth}
\centering
\includegraphics[width=\linewidth]{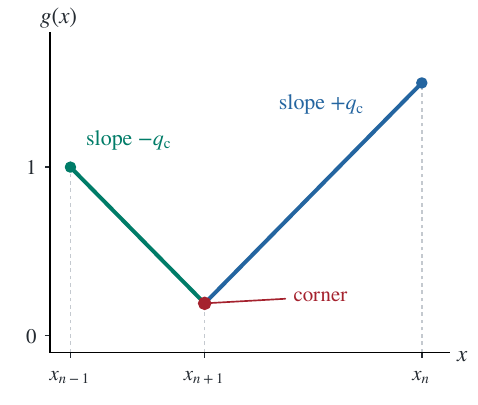}
\par\smallskip
{\small (b) The scalar map at equality.}
\end{minipage}
\caption{The scalar equality case $(r_{n-1},r_n,r_{n+1})=(1,-\phi,-1)$.
(a) The blue and green balls in \eqref{eq:balls} correspond to $x_n$ and
$x_{n-1}$, respectively. Their horizontal diameters share the left endpoint
$r_{n+1}=-1$ on the dashed unit circle. (b) With $x_{n-1}=0$, the scalar
map has slopes $-\qc$ and $+\qc$ on either side of $x_{n+1}$, as in the
four-cycle of Section~\ref{subsec:four-cycle}.}
\label{fig:geometry}
\end{figure}

For a general step in this range, we weight $S_{n+1,n}$
by $a$ and $S_{n+1,n-1}$ by $t$. In \eqref{eq:balls}, the two
displacements $r_n-tv$ and $r_{n-1}+av$ have weighted mean $y$ and
differ by $s_n$, so their weighted sum of squared norms is
$\norm y^2+at\norm{s_n}^2$ by the variance identity. The image differences
have weighted mean $r_{n+1}$ and differ by $v$, giving the corresponding sum
$\norm{r_{n+1}}^2+at\norm v^2$. Since $\qc^2\norm{s_n}^2-\norm v^2=S_{n,n-1}$,
subtracting the image sum from $\qc^2$ times the displacement sum gives
\begin{equation}\label{eq:variance}
 aS_{n+1,n}+tS_{n+1,n-1}
 =\qc^2\norm y^2+at\,S_{n,n-1}-\norm{r_{n+1}}^2.
\end{equation}
The left-hand side is nonnegative, so
$\norm{r_{n+1}}^2\le\qc^2\norm y^2+at\,S_{n,n-1}$. To obtain a bound in terms of
$\norm{r_{n-1}}^2$ that is tight at the scalar step in Figure~\ref{fig:geometry},
we combine the two comparisons with $F_n\ge0$, choosing the weights so that
the linear terms in the expansion about that step cancel. The resulting
identity~\eqref{eq:main-identity} and completed square~\eqref{eq:completion}
in Appendix~\ref{app:identity} express $\norm{r_{n-1}}^2-\norm{r_{n+1}}^2-B_n$ as a
sum of nonnegative terms. The bound on $B_n$ in \eqref{eq:B} and the
definition of $\delta(q)$ in \eqref{eq:delta} now give
\[
 \norm{r_{n-1}}^2-\norm{r_{n+1}}^2\ge B_n\ge\delta(q)\norm{r_{n-1}}^2.
\]
This gives the required decrease for $q<\qc$. At $q=\qc$, we have
$\delta(\qc)=0$ and hence $\norm{r_{n+1}}\le\norm{r_{n-1}}$. If the norms agree, the
squares in \eqref{eq:main-identity} and \eqref{eq:completion} vanish, giving $y=0$,
$p_n=\phi^{-2}d$, $r_{n+1}=-2v$, and $(\beta_n-1+\phi)d=0$. Since $d\ne0$, this
fixes $\beta_n=1-\phi$, so $r_{n-1}=y+(1+\beta_n)d=\phi^{-2}d=p_n$ and $r_n=-\phi r_{n-1}$.
Finally, $1/\alpha=\phi^2+1/2$ gives $v=p_n/\alpha-d=r_{n-1}/2$,
hence $r_{n+1}=-r_{n-1}$.
\end{proof}

\subsection{Energy decrease over two updates}\label{subsec:two-updates}
We prove Theorem~\ref{thm:main} in this section by deriving the two-update
estimate of Proposition~\ref{prop:energy} and iterating it for $q<\qc$.
To prove the two-update estimate, we first show that for $0\le q\le\qc$
the minimum in the next window satisfies
\[
 E_{n+1}=\min\{\norm{r_n}^2,\norm{r_{n+1}}^2\}
 \le (1-\delta(q))\norm{r_{n-1}}^2,\quad n\ge1.
\]
One step later the same estimate compares $E_{n+2}$ with $\norm{r_n}^2$,
so together the two comparisons involve both squared norms in $E_n$.
\begin{proof}[Proof of Proposition~\ref{prop:energy}]
If $r_n=0$, the estimate holds since $E_{n+1}=0$. Otherwise
$r_{n-1}\ne0$ by the stopping rule and $\norm{d_n}\ge\norm{r_{n-1}}/10>0$
by Lemma~\ref{lem:history}, so \eqref{eq:coefficient} determines $\beta_n$.
For $\beta_n\ge-9/20$, \eqref{eq:order} then gives
\[
 \norm{r_{n-1}}^2-\norm{r_n}^2
 =(1+2\beta_n)\norm{d_n}^2
 \ge \tfrac1{10}\norm{d_n}^2
 \ge \tfrac1{1000}\norm{r_{n-1}}^2.
\]
Since $0\le\delta(q)\le1/1000$ by \eqref{eq:delta}, it follows that
$\norm{r_n}^2\le(1-\delta(q))\norm{r_{n-1}}^2$. When $\beta_n<-9/20$,
Proposition~\ref{prop:residual} gives the same upper bound for
$\norm{r_{n+1}}^2$, including at $q=\qc$ where $\delta(\qc)=0$.
In either case the smaller squared norm satisfies the claimed estimate. Moreover, since the window estimate gives $E_{n+1}\le\norm{r_{n-1}}^2$, and
$E_{n+1}\le\norm{r_n}^2$, we have $E_{n+1}\le E_n$.
Since $E_{n+2}\le E_{n+1}$, we can bound $E_{n+2}$ using either residual
in the original window. Applying the estimate first when $r_{n-1}$ leaves
the window and then when $r_n$ leaves gives
\[
 \begin{aligned}
 E_{n+2} \le E_{n+1}\le (1-\delta(q))\norm{r_{n-1}}^2 \quad \text{and} \quad E_{n+2} \le (1-\delta(q))\norm{r_n}^2.
 \end{aligned}
\]
Taking the smaller of the two upper bounds gives $E_{n+2}\le(1-\delta(q))E_n$.
To bound $\norm{r_n}$ by a multiple of $\sqrt{E_n}$, we only need to consider the case $\norm{r_n}>\norm{r_{n-1}}$, since otherwise
$\norm{r_n}=\sqrt{E_n}$. The ordinary step from $x_{n-1}$ to $g(x_{n-1})$
has length $\norm{r_{n-1}}$, and the step estimate \eqref{eq:step-bound} gives
$\norm{x_n-g(x_{n-1})}=\norm{s_n-r_{n-1}}\le q\norm{r_{n-1}}/(1-q)$.
By the triangle inequality,
$\norm{x_n-x_{n-1}}\le\norm{r_{n-1}}/(1-q)$.
Adding and subtracting $g(x_{n-1})$ in $r_n=g(x_n)-x_n$ and using the
Lipschitz condition, we obtain
\[
 \begin{aligned}
 \norm{r_n}
 \le \norm{g(x_n)-g(x_{n-1})}+\norm{x_n-g(x_{n-1})} \le q\norm{x_n-x_{n-1}}+\norm{x_n-g(x_{n-1})}
 \le\frac{2q}{1-q}\norm{r_{n-1}}.
 \end{aligned}
\]
With $K=\max\{1,2q/(1-q)\}$, both cases give
\begin{equation}\label{eq:residual-energy}
 \norm{r_n}\le K\sqrt{E_n}\quad\text{for every }n\ge1.
\end{equation}
For $q<\qc$, we iterate the two-update estimate along the odd and even
indices. Since $E_2\le E_1$, the residual bound gives, for every $n\ge1$,
\[
 \norm{r_n}^2\le K^2 E_n
 \le K^2(1-\delta(q))^{\lfloor(n-1)/2\rfloor}E_1.
\]
Taking $2n$th roots gives $\limsup_{n\to\infty}\norm{r_n}^{1/n}\le(1-\delta(q))^{1/4}$,
since $\lfloor(n-1)/2\rfloor/(2n)\to1/4$. This proves \eqref{eq:root-linear-bound}.
\end{proof}

\begin{proof}[Proof of Theorem~\ref{thm:main}]
Since $q<\qc<1$, the contraction $g$ has a unique fixed point $x_*$.
For every $x_0\in\mathcal H$, \eqref{eq:root-linear-bound} gives
$\limsup_{n\to\infty}\norm{x_n-x_*}^{1/n}\le(1-\delta(q))^{1/4}<1$,
where the strict inequality follows from $\delta(q)>0$ for $q<\qc$.
Thus the AA(1) iterates converge R-linearly to $x_*$ by
Section~\ref{subsec:fixed-point-residuals}.
\end{proof}

\section{AA(1) at the critical Lipschitz constant}\label{sec:critical}
We have left open whether AA(1) converges globally when $\qc\le q<1$.
At $q=\qc$, we construct a scalar map with a corner for which AA(1) can
enter a four-cycle with constant $E_n>0$. In finite dimensions, a positive
limit of $E_n$ at this endpoint requires such a corner, so AA(1) converges
from every starting point if $g$ is differentiable everywhere.
For every $\qc<q<1$, the same AA(1) cycle occurs for a smooth scalar
$q$-Lipschitz map, so no such bound guarantees global convergence.

\subsection{A four-cycle at and above the threshold}\label{subsec:four-cycle}
At $q=\qc$, we adapt the construction of
Mai and Johansson~\cite[Proposition~1 and Appendix~B]{MaiJohansson2020} by taking $g$ to be the odd map
given by $g(x)=-\qc x$ on $[0,1]$ and $g(x)=\qc(x-2)$ for $x\ge1$.
The slope changes sign at $1$ as in Figure~\ref{fig:geometry}(b), and
oddness gives the reflected corner at $-1$. Both slopes have magnitude
$\qc<1$ and $g(0)=0$, so $g$ is globally $\qc$-Lipschitz with unique
fixed point $0$. Two distinct scalar residuals have an affine combination
equal to zero, so the minimizing weights in \eqref{eq:window-update} give
$y_n=0$. Since $g(x_i)=x_i+r_i$, the same weights combine
$(x_{n-1},r_{n-1})$ and $(x_n,r_n)$ to give $(x_{n+1},0)$, the horizontal
intercept of the secant.

Choose $x_0=2+1/\qc$, so $x_1=g(x_0)=1$. Both points lie on the affine
branch $r(x)=g(x)-x=-(1-\qc)x-2\qc$ for $x\ge1$, so the first secant
gives $x_2=-A$, where $A=2\qc/(1-\qc)=\phi^3$. Now $r(1)=-(1+\qc)$
and $r(-A)=4\qc=-\phi r(1)$, as in the equality case of
Proposition~\ref{prop:residual}. These residuals cancel with weights
proportional to $\phi$ and $1$, giving $x_3=(\phi-A)/(1+\phi)=-1$.
The secant through $-A$ and $-1$ extends the left outer branch and gives
$x_4=A$. Thus $(x_3,x_4)=-(x_1,x_2)$, and since $r$ is odd, negating
both inputs negates the secant intercept. The next two updates therefore give
\[
 (x_5,x_6)=(-x_3,-x_4)=(1,-A)=(x_1,x_2).
\]
This ordered pair determines every subsequent step, so AA(1) repeats
$1,-A,-1,A$ with residual magnitudes alternating between $1+\qc$ and
$\phi(1+\qc)$. Hence $E_n=(1+\qc)^2>0$ on the cycle. Therefore, by a smoothing argument, we can prove that the threshold in Theorem~\ref{thm:main} is sharp.

\begin{proposition}\label{prop:smooth-four-cycle}
For each $\qc<q<1$, there exist a smooth globally $q$-Lipschitz map
$\tilde g\colon\RR\to\RR$ fixing zero and $x_0\in\RR$ for which AA(1)
enters a cycle of exact period four at $x_1=\tilde g(x_0)$.
\end{proposition}
\begin{proof}
We construct a smooth map $\tilde g$ satisfying $\tilde g(x)=g(x)$ for
$x\in\{0,x_0,\pm1,\pm A\}$. Then $\tilde g(0)=0$, and the initial
step again gives $x_1=\tilde g(x_0)=1$. At $x_0$ and the four points
of the cycle, the residual $\tilde g(x)-x$ equals $g(x)-x$. Thus the
secant through $x_0$ and $1$ again gives $x_2=-A$, and each subsequent
secant gives the same next iterate.

To interpolate between these values, choose a smooth cutoff
$0\le\chi\le1$ supported in $(0,1)$. Since $\qc/q<1$, we can take
$\chi=1$ on an interval of length greater than $\qc/q$. Its integral
$J=\int_0^1\chi(t)\,dt$ therefore exceeds $\qc/q$, and the normalized
cutoff $\chi/J$ has integral one.
Between consecutive nodes $a<b$, set
\[
 \tilde g'(x)=\frac{g(b)-g(a)}{(b-a)J}\,
 \chi\!\left(\frac{x-a}{b-a}\right).
\]
Set $\tilde g'=0$ at the nodes and outside the interval they span. Since
$\chi$ vanishes near both endpoints of $[0,1]$, $\tilde g'$ is zero in
a neighborhood of every node and is therefore smooth on $\RR$. Define
$\tilde g(x)=\int_0^x\tilde g'(t)\,dt$. For consecutive nodes $a<b$,
the substitution $u=(t-a)/(b-a)$ gives
\[
 \tilde g(b)-\tilde g(a)
 =\int_a^b\tilde g'(t)\,dt
 =\frac{g(b)-g(a)}{J}\int_0^1\chi(u)\,du
 =g(b)-g(a).
\]
Since $\tilde g(0)=g(0)=0$, summing these increments from $0$ in either
direction gives $\tilde g(x)=g(x)$ at every node, so AA(1) enters the
same four-cycle at $x_1=1$. Finally, $|g(b)-g(a)|\le\qc(b-a)$ and
$0\le\chi\le1$ give $\|\tilde g'\|_\infty\le\qc/J<q$, so $\tilde g$ is
globally $q$-Lipschitz.
\end{proof}

\begin{remark}[Gradient descent with AA(1)]\label{rem:four-cycle-gradient}
The smooth function $F(x)=\int_0^x(t-\tilde g(t))\,dt$ satisfies
$F''(x)=1-\tilde g'(x)\ge1-q>0$, so $F$ is strongly convex. Since
$x-F'(x)=\tilde g(x)$, applying AA(1) to gradient descent on $F$ with
step size one gives the same four-cycle from $x_0$.
\end{remark}

\subsection{Convergence for differentiable maps}\label{subsec:smooth}
On the four-cycle at $q=\qc$, the iterates revisit the corners of $g$. With larger Lipschitz constants, we can smooth those corners and preserve the cycle (Proposition~\ref{prop:smooth-four-cycle}). Next we will show that in finite dimension a positive limit of $E_n$ at $q=\qc$ requires a corner of $g$
at an accumulation point of the iterates. For differentiable fixed-point mappings, the
nonincreasing window minimum must therefore tend to zero, so AA(1)
converges globally.
\begin{lemma}\label{lem:equality}
At $q=\qc$, let $(X_0,X_1,X_2)$ be a triple of consecutive iterates
$(x_{n-1},x_n,x_{n+1})$ of AA(1) initialized by $x_1=g(x_0)$, or the
limit of a sequence of such triples, with each component converging in norm. If
$0<\norm{r(X_0)}\le\min\{\norm{r(X_1)},\norm{r(X_2)}\}$, then $X_2$
lies strictly between $X_0$ and $X_1$. Moreover, with $e=r(X_0)/\norm{r(X_0)}$,
the left and right derivatives of $t\mapsto g(X_2+te)$ at $t=0$ are
$-\qc e$ and $\qc e$, respectively.
\end{lemma}
\begin{proof}
To take the limit in the AA(1) update \eqref{eq:update}, we first show
that its coefficient converges. Lemma~\ref{lem:history} gives
$\norm{r_{n-1}-r_n}\ge\norm{r_{n-1}}/10$ for each iterate triple, so
continuity of $r$ gives $\norm{r(X_0)-r(X_1)}\ge\norm{r(X_0)}/10>0$
in the limit. The denominator in \eqref{eq:coefficient} therefore has
a positive limit, and the coefficients converge to the coefficient for
$(X_0,X_1)$. Taking the limit in \eqref{eq:update} now shows that the
update from this pair gives $X_2$. By continuity of norms and inner products,
the limiting triple $(X_0,X_1,X_2)$ satisfies the bounds of
Lemma~\ref{lem:history} and inequalities \eqref{eq:balls} and \eqref{eq:sector}.
We can therefore apply the proof of Proposition~\ref{prop:residual} to this
triple. Since $\norm{r(X_1)}\ge\norm{r(X_0)}$, \eqref{eq:order} gives
$\beta\le-1/2$, and Proposition~\ref{prop:residual} at $q=\qc$ yields
$\norm{r(X_2)}\le\norm{r(X_0)}$. By hypothesis,
$\norm{r(X_0)}\le\norm{r(X_2)}$, so $\norm{r(X_2)}=\norm{r(X_0)}>0$
and the triple satisfies the equality case of Proposition~\ref{prop:residual}.

At equality, $\beta=1-\phi$, $\alpha(X_1-X_0)=r(X_0)$,
$r(X_1)=-\phi r(X_0)$, and $r(X_2)=-r(X_0)$. Since
$1+\beta=\phi^{-2}\in(0,1)$, the mixed residual
$r(X_1)-\beta\bigl(r(X_0)-r(X_1)\bigr)$ vanishes, so
\eqref{eq:window-update} gives $X_2=X_0+\phi^{-2}(X_1-X_0)$.
Thus $X_2$ lies strictly between $X_0$ and $X_1$
on the line $X_0+\RR e$, with $e$ pointing from $X_0$ toward $X_1$. Substituting $g(X_j)=X_j+r(X_j)$ and using
$\phi^{-2}(1+\qc)=2\alpha$ and $1-\phi^{-2}=\phi-1$ gives
\[
 g(X_2)-g(X_0)=-\qc(X_2-X_0)
 \quad\text{and}\quad
 g(X_1)-g(X_2)=\qc(X_1-X_2).
\]
Thus $\norm{g(V)-g(U)}=\qc\norm{V-U}$ for $(U,V)=(X_0,X_2)$ and
$(X_2,X_1)$. For any $W=(1-\lambda)U+\lambda V$ with $\lambda\in(0,1)$,
the triangle inequality and $\qc$-Lipschitz bound give
$\qc\norm{V-U}=\norm{g(V)-g(U)}\le\norm{g(V)-g(W)}+\norm{g(W)-g(U)}
\le\qc(\norm{V-W}+\norm{W-U})=\qc\norm{V-U}$. Equality therefore holds
throughout, so $\norm{g(W)-g(U)}=\lambda\norm{g(V)-g(U)}$ and strict
convexity of the Hilbert norm forces $g(W)-g(U)=\lambda(g(V)-g(U))$.
Hence $g$ is affine on each segment, and the two slopes give the stated
one-sided derivatives at $X_2$.
\end{proof}

\begin{proof}[Proof of Theorem~\ref{thm:smooth}]
Theorem~\ref{thm:main} gives convergence for $q<\qc$. At $q=\qc$,
Proposition~\ref{prop:energy} gives $E_n\downarrow\ell\ge0$, and
\eqref{eq:residual-error}--\eqref{eq:residual-energy} yield
$(1-\qc)\norm{x_n-x_*}\le\norm{r_n}\le K\sqrt{E_n}\le K\sqrt{E_1}$,
so the orbit is bounded. Suppose for a contradiction that $\ell>0$.
For each $k\ge1$, choose $n_k\in\{2k-1,2k\}$ with $\norm{r_{n_k}}^2=E_{2k}$.
In finite dimension (or in a Hilbert space with a relatively compact orbit),
the bounded triples $(x_{n_k},x_{n_k+1},x_{n_k+2})$ have a convergent
subsequence with limit $(X_0,X_1,X_2)$. By continuity of $g$,
$r_{n_k+j}\to r(X_j)$ for $j=0,1,2$. Since $n_k\to\infty$ and
$r_{n_k+1},r_{n_k+2}$ form the window at $n_k+2$, passing to the limit gives
\[
 0<\norm{r(X_0)}^2=\lim_{k\to\infty}E_{2k}=\ell=\lim_{k\to\infty}E_{n_k+2}
   =\min\{\norm{r(X_1)}^2,\norm{r(X_2)}^2\}.
\]
Lemma~\ref{lem:equality} then gives distinct one-sided derivatives $-\qc e$
and $\qc e$ for $t\mapsto g(X_2+te)$ at $t=0$, where
$e=r(X_0)/\norm{r(X_0)}$, contradicting differentiability at $X_2$.
Hence $\ell=0$, so $E_n\to0$ and
$\norm{x_n-x_*}\le K\sqrt{E_n}/(1-\qc)\to0$.
For a nonterminating orbit with $q\le\qc$, we now show that
$r_{n+1}=My_n+o(\norm{r_n})$, where $M=Dg(x_*)$. Write
$g(x_i)=x_*+M(x_i-x_*)+e_i$. Differentiability at $x_*$ and
$(1-q)\norm{x_i-x_*}\le\norm{r_i}$ give $\norm{e_i}=o(\norm{r_i})$.
By \eqref{eq:update}, $x_{n+1}=(1+\beta_n)g(x_n)-\beta_n g(x_{n-1})$,
so $x_{n+1}-(1+\beta_n)x_n+\beta_n x_{n-1}=y_n$ and
$r_{n+1}=g(x_{n+1})-(1+\beta_n)g(x_n)+\beta_n g(x_{n-1})$. Expanding these
three images gives
\[
 r_{n+1}=My_n+e_{n+1}-(1+\beta_n)e_n+\beta_ne_{n-1}.
\]
By \eqref{eq:coefficient} and Cauchy--Schwarz,
$|\beta_n|\norm{d_n}\le\norm{r_n}$ and
$|1+\beta_n|=|\ip{r_{n-1}}{d_n}|/\norm{d_n}^2\le\norm{r_{n-1}}/\norm{d_n}$.
Lemma~\ref{lem:history} gives $\norm{r_{n-1}}\le10\norm{d_n}$, so
$|1+\beta_n|\le10$ and $|\beta_n|\norm{r_{n-1}}\le10\norm{r_n}$.
Moreover, \eqref{eq:residual-energy} gives
$\norm{r_{n+1}}\le K\sqrt{E_{n+1}}\le K\norm{r_n}$. Since
$\norm{e_i}=o(\norm{r_i})$, all three error terms above are $o(\norm{r_n})$.
Because $\norm{y_n}\le\norm{r_n}$, dividing by $\norm{r_n}$ and taking the
limit superior gives the claimed bound, with $\norm{M}_2\le q$ by the
Lipschitz condition.
\end{proof}

\subsection{A two-step local rate for AA(1)}\label{subsec:sharper-rate}
Theorem~\ref{thm:smooth} bounds the asymptotic one-step residual ratio by
$Q=\norm{Dg(x_*)}$, as for ordinary fixed-point iteration. Even if one
AA(1) update nearly attains this bound, can cancellation between $r_n$ and
$r_{n+1}$ at the next update yield a residual root-linear factor below $Q$?
For nonlinear $g$, establishing such a rate requires controlling the
linearization errors, which are weighted by the mixing coefficients. As
De~Sterck and He~\cite{DeSterckHe2022} showed, those coefficients can
depend discontinuously on the stored iterates at the fixed point. Lerman and
Zhang~\cite{LermanZhang2026} (Theorem~7.1) cap the coefficients to control
these errors and obtain a rate below $Q$ under a polynomial condition on
$Dg(x_*)$. Their argument extends to ordinary AA when its coefficients
remain uniformly bounded near $x_*$ (Remark~S7.4 in~\cite{LermanZhang2026}).
For ordinary AA(1), differentiability at $x_*$ and $Q<1$ give this
coefficient bound for every sufficiently close start. Our two-update
estimate then gives the sharper rate under the degree-one polynomial
condition of Theorem~\ref{thm:local-two-step-rate}.

\begin{proof}[Proof of Theorem~\ref{thm:local-two-step-rate}]
Translate $x_*$ to zero and write $g(x)=Mx+h(x)$, where $M=Dg(x_*)$
and $h(x)=o(\norm{x})$. To keep the iterates in a neighborhood where we
control $h$, fix $Q<\theta<1$, set $C=2/(1-\theta)^2$, and choose
$\varepsilon>0$ with $2C\varepsilon\le\theta-Q$. On a sufficiently
small ball $B_\delta(0)$ we have $\norm{h(x)}\le\varepsilon\norm{x}$ and
$\norm{g(x)}\le\theta\norm{x}$, so
$(1-\theta)\norm{x}\le\norm{r(x)}\le(1+\theta)\norm{x}$ there.
Choose $x_0\in B_\delta(0)$ with $C\norm{r_0}<\delta$.

We show by induction that as long as the iteration does not terminate,
$x_n\in B_\delta(0)$ and $\norm{r_n}\le\theta\norm{r_{n-1}}$ for $n\ge1$.
If $x_{n-1},x_n\in B_\delta(0)$ and $0<\norm{r_n}\le\theta\norm{r_{n-1}}$,
then $\norm{d_n}\ge(1-\theta)\norm{r_{n-1}}$. By projection,
$|\beta_n|\norm{d_n}\le\norm{r_n}$, which gives
\[
 |\beta_n|\norm{r_{n-1}}\le\frac{\norm{r_n}}{1-\theta},
 \quad
 |\beta_n|\le\frac{\theta}{1-\theta},
 \quad\text{and}\quad
 |1+\beta_n|\le 1+|\beta_n|\le\frac{1}{1-\theta}.
\]
Using $(1-\theta)\norm{x_j}\le\norm{r_j}$ on $B_\delta(0)$, both
$|1+\beta_n|\norm{x_n}$ and $|\beta_n|\norm{x_{n-1}}$ are at most
$\norm{r_n}/(1-\theta)^2$, so
$|1+\beta_n|\norm{x_n}+|\beta_n|\norm{x_{n-1}}\le C\norm{r_n}$.
At $n=0$ the same bound holds with $\beta_0=0$, $y_0=r_0$, and the older
term omitted. Since $\norm{g(x)}\le\theta\norm{x}\le\norm{x}$ on
$B_\delta(0)$ and $\norm{r_n}\le\norm{r_0}$, the update
$x_{n+1}=(1+\beta_n)g(x_n)-\beta_n g(x_{n-1})$ gives
$\norm{x_{n+1}}\le C\norm{r_n}<\delta$. The residual expansion in
Section~\ref{subsec:smooth} now yields
\[
 \norm{r_{n+1}-My_n}
 \le \norm{h(x_{n+1})}+|1+\beta_n|\norm{h(x_n)}+|\beta_n|\norm{h(x_{n-1})}
 \le 2C\varepsilon\norm{r_n}.
\]
Since $\norm{y_n}\le\norm{r_n}$, we obtain
$\norm{r_{n+1}}\le(Q+2C\varepsilon)\norm{r_n}\le\theta\norm{r_n}$,
closing the induction. The residual bounds on $B_\delta(0)$ then give
$x_n\to0$ and equality of the residual and error root-linear factors.
Along a nonterminating orbit, $\norm{h(x_j)}/\norm{x_j}\to0$, so the same
remainder estimate gives $r_{n+1}=My_n+o(\norm{r_n})$.

At the next update, the least-squares problem minimizes the norm of an
affine combination of $r_n$ and $r_{n+1}=My_n+o(\norm{r_n})$. To bring in
$p(M)=aI+bM$ while controlling the difference between $y_n$ and $r_n$, we
decompose
\[
 a r_n+2bMy_n=p(M)r_n+bM(2y_n-r_n).
\]
Least-squares orthogonality gives $y_n\perp(r_n-y_n)$, so
$\norm{2y_n-r_n}=\norm{r_n}$. We therefore test the affine combination
$(a r_n+2b r_{n+1})/(1+b)$, whose weights sum to one since $p(1)=a+b=1$. Here $b>0$, since $b\le0$ gives $a=1+|b|$ and
$\norm{p(M)}\ge a-|b|Q=1+|b|(1-Q)>Q$, contradicting $\eta<1$. Thus, by minimality,
\[
 \norm{y_{n+1}}
 \le\frac{\norm{a r_n+2b r_{n+1}}}{1+b}
 \le\left(\frac{\norm{p(M)}+bQ}{1+b}+o(1)\right)\norm{r_n}
 =(Q\gamma+o(1))\norm{r_n}.
\]
Since $\norm{y_n}\le\norm{r_n}$, the expansion gives
$\norm{r_{n+1}}=O(\norm{r_n})$ and hence $o(\norm{r_{n+1}})=o(\norm{r_n})$.
Applying it at $n+1$ then yields
$\norm{r_{n+2}}\le(Q^2\gamma+o(1))\norm{r_n}$.
For every $t>Q^2\gamma$, iterating the eventual bound
$\norm{r_{n+2}}\le t\norm{r_n}$ along the even and odd indices gives a
residual root-linear factor at most $\sqrt t$. Letting $t$ decrease to
$Q^2\gamma$ gives the bound $Q\sqrt{\gamma}<Q$, since
$\gamma=(\eta+b)/(1+b)<1$.
\end{proof}

\begin{proof}[Proof of Corollary~\ref{cor:two-step-rate}]
For $q<\qc$, the global Lipschitz bound gives convergence from every start
by Theorem~\ref{thm:main}. At $q=\qc$, Theorem~\ref{thm:smooth} gives
convergence in finite dimension when $g$ is differentiable everywhere.
Along any such nonterminating orbit, the Taylor remainder $e_j$ at $x_j$
is $o(\norm{r_j})$ because $(1-q)\norm{x_j-x_*}\le\norm{r_j}$.
As in the proof of Theorem~\ref{thm:smooth}, the step bound
$|\beta_n|\norm{r_{n-1}}\le10\norm{r_n}$ controls the older term
$\beta_n e_{n-1}$, and the residual expansion gives
$r_{n+1}=My_n+o(\norm{r_n})$ along the original orbit.
The two-update calculation above now gives both residual bounds with the
same $Q$ and $\gamma$. The global residual and error bounds in
Section~\ref{subsec:fixed-point-residuals} give equality of their root-linear factors.
\end{proof}

\paragraph{Affine and self-adjoint maps.}
For an affine map on $\mathcal H$ with derivative $M$, the identity
$r_{n+1}=My_n$ holds exactly with $y_0=r_0$, so the same trial weights give
$\norm{r_{n+2}}\le Q^2\gamma\norm{r_n}$ at every step from every start. For
the same admissible degree-one polynomial $p$, the affine bound of Lerman
and Zhang~\cite{LermanZhang2026} (Theorem~3.1) is $Q\sqrt c$, where
$c-\eta=b\sqrt{1-c^2}$. Since $\gamma-\eta=b(1-\gamma)<b\sqrt{1-\gamma^2}$
and $t-\eta-b\sqrt{1-t^2}$ is increasing on $(0,1)$, we have $\gamma<c$.
Spectral rate bounds for symmetric affine maps were derived by Garner,
Lerman, and Zhang~\cite{GarnerLermanZhang2026}. When $M$ is self-adjoint
with spectrum in $[0,Q]$, taking $p(z)=(2z-Q)/(2-Q)$ gives
$\norm{p(M)}\le Q/(2-Q)$ by the spectral theorem, so the residual
root-linear factor is at most $Q\sqrt{3/(4-Q)}$ for nearby starts and,
under Corollary~\ref{cor:two-step-rate}, from every start.

\paragraph{A nonsymmetric nonlinear example.}
Theorem~\ref{thm:local-two-step-rate} also applies when $Q>\qc$ and $M$ is
nonsymmetric. Taking $x_*=0$ and $x=(u,v)^\top$, consider
\[
 g(x)=Mx+(u^2,0)^\top
 \quad\text{and}\quad
 M=\frac15\begin{pmatrix}-4&-2\\2&-4\end{pmatrix}.
\]
Since $M^\top M=(4/5)I$, we have $\norm{g(x)}/\norm{x}\to Q=2/\sqrt5>\qc$
as $x\to0$, so ordinary fixed-point iteration has asymptotic error ratio $Q$
from every sufficiently close nonzero start. For AA(1), $p(z)=(1+z)/2$
gives $\eta=1/4$ and $\gamma=1/2$, so Theorem~\ref{thm:local-two-step-rate}
bounds the residual root-linear factor by $\sqrt{2/5}\approx0.63246$ for
nearby starts, both for $g$ and for any map with the same derivative at its
fixed point. By comparison, for the affine map $x\mapsto Mx$, minimizing
the refined bound of Lerman and Zhang~\cite{LermanZhang2026} (Theorem~S4.8)
over admissible $p(z)=a+(1-a)z$ yields about $0.69726$ at $a\approx0.54479$.
For ordinary AA(1) on a nonlinear map with derivative $M$, their
Remark~S7.4 gives the upper bound $Q(1-\tau)^{1/4}$, where $\tau\le1/2$ at
degree one by (S1.10)--(S1.11) in~\cite{LermanZhang2026}, so that bound is
at least $Q\,2^{-1/4}\approx0.75212$.

\section{Divergence for memory \texorpdfstring{$m\ge2$}{m at least two}}\label{sec:divergence}
We now study convergence guarantees for Anderson acceleration with memory
$m\ge2$. Unlike AA(1), which converges from every starting point for
$0\le q<\qc$, AA($m$) can diverge for arbitrarily small positive Lipschitz
constants. To prove Theorem~\ref{thm:larger-memory}, we construct for each
$q\in(0,1)$ a smooth $q$-Lipschitz map and a starting point from which the
iterates escape to infinity. Along this orbit the unique least-squares weights
cancel the stored residuals in every full window, even as the actual residual
norms tend to infinity.

\subsection{A scalar orbit that grows every three updates}\label{subsec:aa2-divergence}
Given $m,q,G$ as in Theorem~\ref{thm:larger-memory}, choose $R\ge4$ with
$R^{1/3}>G$. Along a unit direction $e$, the latest three scalar inputs
follow the pattern
\[
 (t,1,2)\longmapsto(1,2,Rt)\longmapsto(2,Rt,R)
 \longmapsto(Rt,R,2R)=R(t,1,2).
\]
In Section~\ref{subsec:larger-divergence} we choose $t<0$ so that the
oldest of the three inputs has nonzero weight in the update from
$(t,1,2)$ to $Rt$.
Write $\zeta_i$ and $h_i$ for the scalar input and image along $e$, and
$f_i=h_i-\zeta_i$ for the scalar residual. To produce the next input
$\zeta_{n+1}$ and cancel the scalar residual, the affine weights must satisfy
\begin{equation}\label{eq:scalar-window}
 \sum_{i\in I_n}a_i(1,\zeta_i,f_i)=(1,\zeta_{n+1},0).
\end{equation}
For three noncollinear points $(\zeta_i,f_i)$, these weights are the
unique affine coordinates of $(\zeta_{n+1},0)$. We start the repeating orbit at scale $2$ with $\zeta_{m+1}$, the first
output of a full window, so its successive triples are
\begin{equation}\label{eq:three-step-nodes}
 (\zeta_{m+1+3k},\zeta_{m+2+3k},\zeta_{m+3+3k})=2R^k(t,1,2)
 \quad(k\ge0).
\end{equation}
Set $h_i=u\zeta_i$ at the first two points of each triple and $h_i=v\zeta_i$
at the third, with $u=q/3$ and $v=q/2$. Each group of three consecutive
points then has two distinct points on $f=(u-1)\zeta$ and a third off that
line. Thus \eqref{eq:scalar-window} determines the three-point weights in
each phase, and rescaling the inputs and residuals leaves those weights
unchanged. Every tail entry is nonzero, so $\zeta_{n+3}=R\zeta_n$ gives
$|\zeta_n|\to\infty$.

\subsection{Unique weights in each full window}\label{subsec:larger-divergence}
To make AA select the scalar weights, we choose the transverse
components of the samples. Write the inputs and images as
$X_i=\zeta_i e+\varepsilon z_i$ and $Y_i=h_i e+\varepsilon k_i$, where
$e=m^{-1/2}\mathbf1$, $z_i,k_i\in e^\perp$, and $\varepsilon>0$.
The sampled residual is $r_i=Y_i-X_i=f_i e+\varepsilon w_i$ with
$w_i=k_i-z_i$. When $a_n\ne0$, we can solve $\sum_i a_iw_i=0$ for
$w_n$ and then set the transverse component of the next input by
\[
 w_n=-\frac{1}{a_n}\sum_{i=n-m}^{n-1}a_i w_i
 \quad\text{and}\quad z_{n+1}=\sum_{i=n-m}^n a_i z_i.
\]
Together with \eqref{eq:scalar-window} this gives $\sum_i a_i r_i=0$ and
$X_{n+1}=\sum_i a_iY_i$. If the preceding $m$ residuals are independent,
the $m+1$ residuals have rank $m$, so their zero relation is unique up
to scale, and $\sum_i a_i=1$ fixes that
scale. In the expression for $r_n$ in terms of the preceding residuals,
the coefficient of $r_{n-m}$ is $-a_{n-m}/a_n$. Thus a nonzero oldest
weight keeps the next $m$ residuals independent.

\paragraph{Memory two.}
At the return from $(t,1,2)$ to $Rt$, the residual secant through
$(1,u-1)$ and $(2,2(v-1))$ has horizontal intercept
$p=2(u-v)/(1+u-2v)=-q/(3-2q)<0$. Taking $Rt=p$ would give zero
weight to $t$, so we set $t=p(1+\eta)/R$ for small $\eta>0$.
For the weights $a_t,a_1,a_2$ on $(t,1,2)$, the residual constraint
in \eqref{eq:scalar-window} gives $2(v-u)a_2=(1-u)Rt$. The sum and
input constraints give $(t-1)a_t=Rt-1-a_2$, hence
\[
 a_t=-\frac{\eta}{1-t}\quad\text{and}\quad a_2=(p-1)(1+\eta).
\]
Both endpoint weights are negative, and $a_2$ stays nonzero at $\eta=0$.
The other two targets, $R$ and $2R$, exceed every input in their
respective windows. For two positive inputs the residuals are negative
and strictly decreasing in $\zeta$ (Appendix~\ref{app:sampled-orbit}), so
their secant zero lies below the smaller input. For inputs of opposite
signs it lies between them. No pair can therefore produce either target
with zero scalar residual, so both updates use all three weights even at $\eta=0$.

\paragraph{Larger memories.}
For $m\ge3$, the next window still contains $r_{n-2},r_{n-1},r_n$.
If weights on those three residuals alone give zero mixed residual, the
same weights still attain the minimum at the next step. Uniqueness would
then force AA to reuse them, giving $x_{n+2}=x_{n+1}$.
Once the latest three inputs lie in the tail, we therefore
give the oldest input weight $a_{n-m}=\eta$ and set $a_i=0$ for
$n-m<i<n-2$. The latest three weights solve
\[
 \sum_{i=n-2}^n a_i(1,\zeta_i,f_i)
 =(1,\zeta_{n+1},0)-\eta(1,\zeta_{n-m},f_{n-m}).
\]
When the whole window lies in the tail, rescaling by
\eqref{eq:three-step-nodes} leaves one system per phase. At $\eta=0$
these are precisely the three nonsingular memory-two systems, each with
$a_n\ne0$. By continuity, one sufficiently small $\eta>0$ keeps
$a_n\ne0$ in all three phases, and the weights repeat every three updates.
Appendix~\ref{app:divergence-startup} shows that for every $m\ge2$ the
oldest and newest weights are also nonzero in each full window that
contains a startup point.

\subsection{Realizing the orbit with a smooth contraction}\label{subsec:divergence-realization}
To interpolate all samples by one smooth $q$-Lipschitz map, we need a
single $\varepsilon>0$ keeping all coordinate chord slopes close to the
scalar slopes in $(0,q)$. For this it suffices to keep $\norm{z_n}$ and
$\norm{w_n}$ proportional to $|\zeta_n|$ by bounding the transverse
slopes and residual ratios along the tail. In each transverse coordinate,
write $z_j,w_j$ for the corresponding entries and define
\[
 \ell_j=\frac{z_j-z_{j-1}}{\zeta_j-\zeta_{j-1}}
 \quad\text{and}\quad \omega_j=\frac{w_j}{f_j}.
\]

\begin{lemma}\label{lem:transverse-bounds}
Fix $m\ge2$. At a return step $n$ with the whole window in the tail,
let $H$ be the window of slopes $(\ell_{n-m+1},\ldots,\ell_n)$ or of
residual ratios $(\omega_{n-m},\ldots,\omega_{n-1})$. For all
sufficiently small $\eta>0$, the maximum norm of every subsequent
window of the same kind is at most $C\norm{H}_\infty$, where $C$ is
independent of the initial entries.
\end{lemma}
\begin{proof}
Since $\sum_i a_i=1$, we have $z_{n+1}-z_n=\sum_i a_i(z_i-z_n)$.
Expanding each difference in consecutive displacements and dividing by
$\zeta_{n+1}-\zeta_n$ expresses $\ell_{n+1}$ as a linear function of
$\ell_{n-m+1},\ldots,\ell_n$. Likewise, $\sum_i a_i f_i\omega_i=0$
determines $\omega_n$ from $\omega_{n-m},\ldots,\omega_{n-1}$ since
$a_n f_n\ne0$. Both recurrences preserve constants, as seen by taking
$z_i=c\zeta_i$ and $w_i=cf_i$. Their coefficients vary continuously
with $\eta$ and repeat every three updates.

At $\eta=0$, only indices $n-1,n$ carry weight at the normalized return
to $Rt=p$. Thus $(\zeta_{n+1},z_{n+1})$ lies on the line through
$(\zeta_{n-1},z_{n-1})$ and $(\zeta_n,z_n)$. Each later update uses
only the latest three points, so they stay on this line and every new
slope equals $\ell_n$. For the ratios, $a_{n-1}f_{n-1}=-a_nf_n\ne0$
at the return gives $\omega_n=\omega_{n-1}$. If the preceding two
ratios equal $c$, scalar cancellation at the next step $j$ gives
$a_jf_j(\omega_j-c)=0$, so this value also persists. After at least $m$
updates, every entry in either window equals its original last entry $H_m$.
Choosing a block length divisible by three and at least $m$ makes each
block start at a return, with block map $JH=H_m\mathbf1$ at $\eta=0$.

For positive $\eta$, the block map $P$ is a finite product of phase maps.
By continuity, $\norm{P-J}_\infty<1/4$
for both windows when $\eta$ is sufficiently small. Write
$D(H)=\max_j H_j-\min_j H_j$. Since both maps fix constants,
\[
 \norm{PH-H_m\mathbf1}_\infty
 =\norm{(P-J)(H-H_m\mathbf1)}_\infty\le D(H)/4.
\]
Thus $D(PH)\le D(H)/2$, so $D(P^kH)\le 2^{-k}D(H)$ and the last entry
changes by at most $2^{-k}D(H)/4$ from block $k$ to $k+1$ ($k\ge0$).
Summing these changes gives
$\norm{P^kH}_\infty\le|H_m|+\frac32 D(H)\le 4\norm{H}_\infty$ for every
$k\ge0$. The finitely many partial products within a block bound the
intermediate entries by $C\norm{H}_\infty$ as well.
\end{proof}

\begin{proof}[Proof of Theorem~\ref{thm:larger-memory}]
Starting from $X_1=Y_0$, the first three full updates produce the scalar
triple $2(t,1,2)$. Appendix~\ref{app:divergence-startup} shows that the
minimizing weights are unique throughout startup and that the initial
coordinates, slopes, and residual ratios are uniformly bounded for small
$\varepsilon>0$. The tail recurrences are independent of $\varepsilon$,
so Lemma~\ref{lem:transverse-bounds} gives uniform bounds throughout
the tail. Bounded ratios give $\norm{w_n}\le C|\zeta_n|$ since
$|f_n|\le|\zeta_n|$. For $n$ in triple $k$, \eqref{eq:three-step-nodes}
gives $\sum_{j=1}^n|\zeta_j-\zeta_{j-1}|=O(R^k)$ and
$|\zeta_n|\ge2\min\{|t|,1\}R^k$. Summing the transverse displacements
using the slope bound therefore gives $\norm{z_n}\le C|\zeta_n|$ as well.

With these bounds, Appendix~\ref{app:sampled-orbit} chooses one
$\varepsilon>0$ and constructs a smooth separable map $g$ fixing the
origin, with $0<g_j'<q$ in each coordinate and $g(X_n)=Y_n$ for every
$n$. Hence $g$ is globally $q$-Lipschitz, and starting AA($m$) at
$x_0=X_0$ gives $x_n=X_n$ for every $n$. We have $\norm{x_n}\ge|\zeta_n|\to\infty$,
and $r_n=f_n e+\varepsilon w_n$ with $w_n\perp e$ gives
\[
 (1-v)|\zeta_n|\le\norm{r_n}\le C'|\zeta_n|.
\]
Since $\zeta_{n+3}=R\zeta_n$ in each tail phase, the residual root-linear
factor is $R^{1/3}>G$.
\end{proof}

\begin{remark}[A strongly contracting example]\label{rem:small-q-divergence}
For $q=1/100$ and $R=4$, the map in Theorem~\ref{thm:larger-memory}
satisfies $\norm{g(x)}\le\norm{x}/100$ for every $x$, and corresponds by
Remark~\ref{rem:gradient-descent} to a unit gradient step for a smooth
strongly convex objective with condition number at most $100/99$, yet the
residual root-linear factor for the AA($m$) iterates is $\sqrt[3]{4}$.
\end{remark}

\section{Conclusion}\label{sec:conclusion}
Undamped Anderson acceleration exhibits a sharp divide between memory one
and larger memories because it minimizes the mixed residual $y_n$ rather
than $r_{n+1}$. For AA(1), Lipschitz comparisons against the two stored
iterates still force the smaller window residual to decrease over two
updates whenever $q<\qc$, and at $q=\qc$ avoiding decrease forces opposite
slopes $-\qc$ and $+\qc$ to meet at a corner of $g$, which
differentiability rules out in finite dimension. Global convergence then
carries every starting point into the local two-step rate below
$\norm{Dg(x_*)}$.

For $m\ge2$, the least-squares step can set $y_n=0$ in every full window
while the iterates diverge exponentially, even for gradient steps on
strongly convex objectives with condition number arbitrarily close to one.
Since the damped update
$x_{n+1}=\sum_{i\in I_n}a_{n,i}x_i+\omega y_n$ ($0<\omega<1$) agrees with
the undamped update whenever $y_n=0$, it reproduces the divergent tail
from any full window of Section~\ref{sec:divergence}. It remains open
whether startup from $x_1=x_0+\omega r_0$ can restore a positive Lipschitz
threshold, which safeguards, such as restarts or coefficient bounds,
guarantee global convergence for AA($m$) under a Lipschitz condition alone,
and whether convergence at $q=\qc$ extends to infinite-dimensional Hilbert
spaces without compactness.

\appendix
\section{The weighted residual estimate near equality}\label{app:identity}
Fix a step $n$ in Case~2 of Section~\ref{subsec:new-residual} and write
$\beta=\beta_n\in[-9/10,-9/20]$. To prove
$\norm{r_{n-1}}^2-\norm{r_{n+1}}^2\ge B_n$ for
Proposition~\ref{prop:residual} and identify the equality terms, we
express $\norm{r_{n-1}}^2-\norm{r_{n+1}}^2-B_n$ as a positive combination
of $F_n$, $S_{n+1,n}$, and $S_{n+1,n-1}$ plus a square $k\norm W^2$ and a
quadratic remainder $\mathcal R$ whose weights cancel the first-order terms
about the scalar configuration in Figure~\ref{fig:geometry}. At that
configuration, $\beta=b_0=1-\phi$, $y=0$, $p_n=\phi^{-2}d$, and
$r_{n+1}=-2v$. To expand about this configuration, write $\xi=\beta-b_0$
and set $Z=(\alpha/2)y$, $T=\phi^{-3}\xi d$, and $Y=p_n-\phi^{-2}d$.
Here $Z\perp T$ since $y\perp d$. Using the AA weights $a=1-t$ and
$t=-\beta$, we weight the nonnegative Lipschitz comparisons $S_{n+1,n}$
and $S_{n+1,n-1}$ by $\lambda_1=L(a-\tau)$ and $\lambda_2=L(t+\tau)$. The normalized weights
$a-\tau,t+\tau$ shift the mean displacement to $y+\tau s_n$ and the mean
image difference to $r_{n+1}+\tau v$, so the variance identity in \eqref{eq:variance} gives
\[
 \lambda_1 S_{n+1,n}+\lambda_2 S_{n+1,n-1}
 =L\bigl[\qc^2\norm{y+\tau s_n}^2
   +(a-\tau)(t+\tau)S_{n,n-1}-\norm{r_{n+1}+\tau v}^2\bigr].
\]
After subtracting this sum from $\norm{r_{n-1}}^2-\norm{r_{n+1}}^2$,
we seek a square $k\norm W^2$ with $k>0$ and $W=-r_{n+1}-2v$, which
vanishes at the scalar configuration. Matching the coefficients of
$\norm{r_{n+1}}^2$ and $\ip{r_{n+1}}{v}$ gives $L-1=k$ and $L\tau=2k$.
Thus $L\norm{r_{n+1}+\tau v}^2-\norm{r_{n+1}}^2=k\norm W^2-(4k/L)\norm v^2$,
and the two comparison weights become $\lambda_1=La-2k$ and $\lambda_2=Lt+2k$.

We next subtract $B_n+\lambda_F(\xi)F_n$ using \eqref{eq:B} and
\eqref{eq:F}, with the weight $\lambda_F(\xi)$ to be determined.
With $p_n=\phi^{-2}d+Y$, $v=p_n/\alpha-d$,
and $r_{n-1}=y+(\phi^{-2}+\xi)d$, the first-order terms about the scalar
configuration have the form $C_\xi\,\xi\norm d^2+C_Y\ip Yd$.
Since $y\perp d$, the linear part of $F_n=\ip{p_n}{r_{n-1}-p_n}$ is
$\phi^{-2}(\xi\norm d^2-\ip Yd)$. Adding the two coefficients therefore
eliminates $\lambda_F(0)$. We first cancel their sum to determine $k$,
then set $C_\xi=0$ to determine $\lambda_F(0)$ and cancel $C_Y$ as well.
With $\sigma=\sqrt5$,
the two equations are
\[
 \begin{aligned}
 C_\xi+C_Y=\phi^{-5}-\phi^4 k=0
 &\implies k=\phi^{-9},\\
 C_\xi=\frac{\alpha}{2\phi}-\phi^2 k-\phi^{-2}\lambda_F(0)=0
 &\implies \lambda_F(0)=\frac{60-26\sigma}{11}.
 \end{aligned}
\]
Since $F_n$ vanishes at the scalar configuration, these cancellations
leave the slope of $\lambda_F$ free. Taking
$\lambda_F(\xi)=\lambda_F(0)+\xi/2$, $A=9-\sigma$, and
$D_0=(575+123\sigma)/44$ gives
\begin{align}
 \norm{r_{n-1}}^2-\norm{r_{n+1}}^2
 ={}&B_n+\lambda_F(\xi)F_n+\lambda_1 S_{n+1,n}+\lambda_2 S_{n+1,n-1}+k\norm W^2
       +\mathcal R,\label{eq:main-identity}\\
 \mathcal R={}&A\norm Z^2+D_0\norm T^2+f(\xi)\norm Y^2
       +2b(\xi)\ip ZY+2c(\xi)\ip TY,\label{eq:remainder}
\end{align}
where
\begin{gather*}
 b(\xi)=\sigma-5-\frac{4+\sigma}{4}\xi
 \quad\text{and}\quad
 c(\xi)=-\frac{217+9\sigma}{88}+\frac{21\sigma-32}{4}\xi,\\
 f(\xi)=\frac{5+7\sigma}{11}
          +\left(\frac{13}{2}-2\sigma\right)\xi-(14\sigma-26)\xi^2.
\end{gather*}
The bounds $78/35<\sigma<56/25$ give $\xi\in[-2/7,1/5]$ and
$\lambda_F(0)>4/25>1/7$, so $\lambda_F(\xi)>0$. Also
$0<k=1/(38+17\sigma)<1/72$, $a\ge1/10$, and $t\ge9/20$, so
$\lambda_1=La-2k>1/10-1/36>0$ and $\lambda_2=Lt+2k>0$. To prove $\mathcal R\ge0$, we complete the square in $Y$. Orthogonality
of $Z$ and $T$ eliminates their cross term, so for $f>0$,
\eqref{eq:remainder} becomes
\begin{equation}\label{eq:completion}
 \mathcal R=f\left\|Y+\frac b f Z+\frac c f T\right\|^2
       +\frac{Af-b^2}{f}\norm Z^2+\frac{D_0f-c^2}{f}\norm T^2.
\end{equation}
It suffices to prove $P=Af-b^2>0$ and $Q=D_0f-c^2>0$, since
$Af=P+b^2$ then gives $f>0$ as well. Both quadratics are concave in
$\xi$ because $14\sigma-26>0$, so we check the endpoints of
$[-2/7,1/5]$. The bounds on $\sigma$ give $f>6/7$ and $|b|<7/3$
at $-2/7$, and $f>2$ and $|b|<7/2$ at $1/5$, with $|c|<4$ at both
endpoints. Since $A>20/3$ and $D_0>19$, we obtain $P>17/63$ and
$Q>2/7$ throughout. Thus $\mathcal R\ge0$, and \eqref{eq:main-identity}
gives $\norm{r_{n-1}}^2-\norm{r_{n+1}}^2\ge B_n$ since $F_n,S_{n+1,n},S_{n+1,n-1}\ge0$.
Moreover, \eqref{eq:completion} gives $\mathcal R=0$ if and only if
$Z=T=Y=0$, so equality in $\norm{r_{n-1}}^2-\norm{r_{n+1}}^2\ge B_n$ holds
if and only if $Z=T=Y=W=0$ and $F_n=S_{n+1,n}=S_{n+1,n-1}=0$.

\section{Details of the divergence construction}\label{app:divergence}
Given the tail orbit and transverse growth bounds of
Section~\ref{sec:divergence}, this appendix completes the proof of
Theorem~\ref{thm:larger-memory}. Subsection~\ref{app:divergence-startup}
connects $X_1=Y_0$ to the tail with unique AA($m$) weights and uniformly
bounded initial transverse data as $\varepsilon\downarrow 0$, and
Subsection~\ref{app:sampled-orbit} chooses a small $\varepsilon>0$ and
builds a smooth separable $q$-Lipschitz map $g$ realizing $x_n=X_n$.

\subsection{Standard initialization and uniqueness}\label{app:divergence-startup}
To reach the tail in \eqref{eq:three-step-nodes} from the fixed-point step,
take $\zeta_0=1$, $h_0=\zeta_1=u$, and $z_0=k_0=z_1=0$, so that $X_1=Y_0$.
Set $h_i=v\zeta_i$ for $1\le i\le m$ and choose $w_1,\ldots,w_{m-1}$ as
an orthonormal basis of $e^\perp$. Since $Y_0-X_0=(u-1)e\ne0$, the
first $m$ residuals $Y_i-X_i=f_i e+\varepsilon w_i$, $0\le i<m$,
are linearly independent for $\varepsilon>0$. In a partial window
$1\le n<m$, write $a=(a_1,\ldots,a_n)$ and $a_0=1-\sum_{i=1}^n a_i$.
With $d_i=f_i-f_0=1-u-(1-v)\zeta_i$, orthonormality gives the squared
mixed residual norm $(f_0+\sum_{i=1}^n a_i d_i)^2+\varepsilon^2\norm a^2$.
The second term makes this objective strictly convex, so the unique minimizer has
$a_i=-f_0d_i/(\varepsilon^2+D_n)$, where $D_n=\sum_{i=1}^n d_i^2$ and $D_0=0$.

To check the spacing of the startup inputs, substitute these weights into
$\zeta_{n+1}=u+\sum_{i=1}^n a_i(v\zeta_i-u)$. The identity
$ud_i-f_0(v\zeta_i-u)=(v-u)\zeta_i$ gives
$(\varepsilon^2+D_n)\zeta_{n+1}=\varepsilon^2u+(v-u)\sum_{i=1}^n d_i \zeta_i$.
Subtracting the corresponding identity at $n-1$, with $\zeta_1=u$, gives
$\zeta_{n+1}/\zeta_n=(\varepsilon^2+D_{n-1}+(v-u)d_n)/(\varepsilon^2+D_n)$
for $1\le n<m$.
For $0<\zeta_n<1$, the identity $d_n-(v-u)=(1-v)(1-\zeta_n)>0$ places this
ratio in $(0,1)$. Thus $0<\zeta_m<\cdots<\zeta_1=u<1$ even in the limiting
recurrence at $\varepsilon=0$. By continuity the startup spacing stays
uniformly positive and the weights stay bounded, so
$z_{n+1}=\sum_{i=0}^n a_i k_i$ gives bounded transverse coordinates through $z_m$.

The first $m$ residuals are independent, so by
Section~\ref{subsec:larger-divergence} it suffices to check that the
oldest and newest weights are nonzero in each full startup window.
At the first three full updates, $n=m,m+1,m+2$, we use only the oldest
and two newest inputs in \eqref{eq:scalar-window} to map
$(1,\zeta_{m-1},\zeta_m)\mapsto 2t$, $(\zeta_1,\zeta_m,2t)\mapsto 2$,
and $(\zeta_2,2t,2)\mapsto 4$, producing the first tail triple in
\eqref{eq:three-step-nodes}.
Each triple has two distinct points on one residual line and a third off
it, so \eqref{eq:scalar-window} determines the three weights. A weight
could vanish only if the secant through the other two points crossed the
horizontal axis at the target. At the first step the intercept is zero on the $v$-line and
$(v-u)\zeta_i/d_i>0$ for the pair $1,\zeta_i$, which excludes $2t<0$.
The next two targets exceed all their inputs, so the secant-intercept
argument in Section~\ref{subsec:larger-divergence} excludes any two-point
solution.
At $\varepsilon=0$ the triples remain noncollinear and the comparisons
strict, so the selected weights have finite nonzero limits.

From $n=m+3$ onward the latest three inputs lie in the tail. For $m=2$
they already fill the window by Section~\ref{subsec:larger-divergence},
while for $m\ge3$ the oldest input remains a startup sample through
$n=2m+1$ with weight $a_{n-m}=\eta$. At
$(\eta,\varepsilon)=(0,0)$ its contribution vanishes, leaving a
nonsingular three-point tail system with $a_n\ne0$. By continuity, one
small $\eta>0$ keeps $a_n$ bounded away from zero in these finitely many
windows and all three tail phases for sufficiently small $\varepsilon>0$.
The induction now gives a unique minimizer at every full step, where the
update has the sequential secant form of Birgin and Mart\'inez~\cite[Eq.~(2)]{BirginMartinez2022}.
The recursions for $w_n$ and $z_{n+1}=\sum_i a_i k_i$ give bounded vectors
through the first return with a full tail window. Since the scalar spacings
and $|f_i|$ stay away from zero over these finitely many steps, the initial
transverse slopes and residual ratios are uniformly bounded as $\varepsilon\downarrow0$.

\subsection{Realization by a smooth contraction}\label{app:sampled-orbit}
To bound the scalar chord slopes away from $0$ and $q$, write
$h_i=\sigma_i \zeta_i$ with $\sigma_i\in\{u,v\}$ and set
$\bar\sigma=(u+v)/2$. For samples on different lines,
$\bigl|(h_i-h_j)/(\zeta_i-\zeta_j)-\bar\sigma\bigr|
\le\tfrac{v-u}{2}(|\zeta_i|+|\zeta_j|)/|\zeta_i-\zeta_j|$.
The last ratio is one for inputs of opposite signs. For positive inputs
on different lines it is at most three, since the larger is at least twice
the smaller. Indeed, the positive tail nodes are $2R^k,4R^k$ with $R\ge4$,
and the startup consists of $1$ and $v$-line inputs at most $u<1/3$.
Chords on the same line and chords to the origin have slope $u$ or $v$,
so all scalar chord slopes lie in
$[2u-v,2v-u]=[q/6,2q/3]$.

Since the negative tail also scales by $R$, $|\zeta_i|+|\zeta_j|\le3|\zeta_i-\zeta_j|$
for every pair involving a tail point. Together with the tail bound
$\norm{z_i}+\norm{w_i}\le C|\zeta_i|$ and the bounded, uniformly separated
startup, this bounds all divided differences of $z$ and $k=z+w$, including
those from the origin. The chord slopes for $X_{ij}=\zeta_i/\sqrt m+\varepsilon z_{ij}$
and $Y_{ij}=h_i/\sqrt m+\varepsilon k_{ij}$ therefore differ from the scalar
slopes by $O(\varepsilon)$ uniformly over all pairs and coordinates.
For small $\varepsilon>0$, the inputs retain their order and all coordinate
slopes lie in $[q/8,3q/4]$. The tail bound gives
$|X_{ij}|\ge|\zeta_i|/(2\sqrt m)$, so the nodes have no finite accumulation
point and are unbounded in both directions.

Normalizing a smooth cutoff valued in $[0,1]$, supported in $(0,1)$ and
equal to one on an interval of length $3/4$, gives a function $\psi$ with integral
one and supremum at most $4/3$. On each coordinate gap
$(a,a+b)$ of chord slope $c$, prescribe the derivative
$q/4+(c-q/4)\psi((x-a)/b)$. It integrates to $bc$ and lies in
$[q/12,11q/12]$ since $c\in[q/8,3q/4]$. The derivatives agree with
$q/4$ near every node, so integration from $(0,0)$ gives a smooth interpolant on $\RR$.

The coordinate derivative bounds make the resulting separable map $g$
globally $q$-Lipschitz, with $g(0)=0$ and $g(X_n)=Y_n$ for every $n$.
Starting at $x_0=X_0$ gives $x_1=g(X_0)=Y_0=X_1$. If $x_i=X_i$ on
$I_n$, the residuals there equal $Y_i-X_i$ and are nonzero since $f_i\ne0$.
The unique weights from Appendix~\ref{app:divergence-startup} then give
$x_{n+1}=\sum_{i\in I_n}a_iY_i=X_{n+1}$, proving $x_n=X_n$ for every $n$.

\newpage

\section*{AI Statement}
The authors conceived the research problem, conducted the literature review,
and determined the scope and direction of the results. Codex was used in
a supporting role to assist with select algebraic calculations, refine
intermediate bounds, organize the exposition, and check the manuscript for
clarity and consistency. All mathematical arguments, proofs, and claims were
reviewed and verified by the authors, who take full responsibility for the
content of the paper.

\bibliographystyle{abbrvnat}
\bibliography{references}

\end{document}